\documentclass[a4paper,UKenglish,nolineno]{socg-lipics-v2021}

\hideLIPIcs  

\title{The Complexity of Computing Homology and Homotopy Groups of Finite Topological Spaces}

\titlerunning{Complexity of Computing Homology and Homotopy Groups of Finite Spaces} 

\author{Florian Russold}{Max Planck Institute of Molecular Cell Biology and Genetics, Germany}{russold@mpi-cbg.de}{https://orcid.org/0009-0003-2978-0477}{} 

\authorrunning{Florian Russold} 

\Copyright{Florian Russold} 



\category{} 

\relatedversion{} 

\usepackage{mathtools}
\usepackage{adjustbox}
\usepackage{booktabs}
\usepackage{tabularx}
\usepackage{tikz-cd}
\usetikzlibrary{arrows.meta}

\newcommand{\F}{\mathbb{F}}
\newcommand{\N}{\mathbb{N}}
\newcommand{\Z}{\mathbb{Z}}
\newcommand{\logeq}{\mathrel{\vcentcolon\Longleftrightarrow}}
\newcommand{\RH}{\widetilde{H}}
\newcommand{\id}{\mathrm{id}}
\newcommand{\Vect}{\mathbf{Vect}_{\F}}
\newcommand{\Ext}{\operatorname{Ext}}
\newcommand{\Tor}{\operatorname{Tor}}
\newcommand{\Hom}{\operatorname{Hom}}

\DeclareMathOperator{\im}{\mathrm{im}}
\DeclareMathOperator{\Span}{\mathrm{span}}
\DeclareMathOperator{\cone}{\mathrm{Cone}}
\DeclareMathOperator{\rank}{\mathrm{rank}}

\mathchardef\originalminus=\mathcode`\-
\newcommand*{\scaledminus}[2]{\scalebox{0.85}[1]{$#1#2$}}

\begingroup
  \catcode`\-=\active
  \gdef-{\mathbin{\mathpalette\scaledminus\originalminus}}
\endgroup

\AddToHook{cmd/newmcodes@/before}{\mathcode`\-=\originalminus\relax}
\AtBeginDocument{\mathcode`\-="8000\relax}

\begin{document}

\maketitle

\begin{abstract}
We study the complexity of computing the homology and homotopy groups of finite topological spaces, which are equivalent to preorders or, in the $T_0$ case, to posets. Given the Hasse diagram of a poset $P$ and a degree $\ell\geq 2$, we show that for both $H_\ell(P)$ and $\pi_\ell(P)$, deciding nonvanishing is NP-hard and computing the rank is \#P-hard, even when $P$ is $(\ell-1)$-connected. These hardness results extend to finite spaces given by a basis of the topology or a preorder digraph and to clique complexes of comparability graphs. Our proof provides a polynomial-time construction of a poset whose weak homotopy type encodes the satisfying assignments of a given CNF formula. For a formula $\varphi$ on $n\geq 3$ variables, the poset $P_\varphi$ is weakly equivalent to a bouquet of spheres in dimensions $n-1$ and $n$, with exactly one $(n-1)$-sphere for each satisfying assignment. Thus SAT reduces to computing $H_{n-1}(P_\varphi)$ or $\pi_{n-1}(P_\varphi)$. We also prove that computing homological dimension and connectivity is NP-hard and testing whether reduced homology vanishes throughout a prescribed range ($i\leq\ell$ or $i\geq\ell$) is coNP-hard when a simplicial complex is given by its facets or as the clique complex of a graph. This resolves open questions of Adamaszek and Stacho. Moreover, we derive hardness results for path and directed flag homology, Ext and Tor over posets, sheaf cohomology, cosheaf and Möbius homology, Betti tables, and Hochschild cohomology of incidence algebras.
\end{abstract}


\section{Introduction} \label{sec:introduction}

The complexity of extracting topological information from finite representations of spaces is a fundamental question in computational topology. Spaces are often represented by simplicial or CW complexes and studied through their homology and homotopy groups. For a degree $\ell\in\N_0$ and a simplicial complex $K$ given by a list of all its simplices, $H_\ell(K)$ can be computed in polynomial time \cite{KannanBachem1979}, while in general there is no algorithm to compute $\pi_\ell(K)$ \cite{CollinsMiller1999}. If $K$ is simply connected, $\pi_\ell(K)$ is computable \cite{Brown1957}, but computing its rank is known to be \#P-hard \cite{Anick1989,CadekEtAl2014}. To our knowledge, it remains open whether deciding nonvanishing is NP-hard in this setting. Regular CW complexes also allow for polynomial-time homology computations \cite{DlotkoKaczynskiMrozekWanner2011}. 

Both types of complexes can be described by their face posets. These posets have a direct topological interpretation because finite posets correspond to finite topological $T_0$-spaces. The finite space associated with a face poset has the same weak homotopy type as the original complex \cite{Barmak2011,McCord1966}. Thus a face poset is itself a finite topological model of the space, and the preceding results apply to computing homology and homotopy groups for this class of finite spaces. This raises the question whether homology can also be computed in polynomial time for arbitrary finite spaces given by preorders or, in the $T_0$ case, by posets. In this article, we address this question and also the question whether deciding nonvanishing of a specified homotopy group is NP-hard for general simply connected finite spaces.

\subsection{Finite topological spaces, preorders, and posets} \label{subsec:preorders-finite-spaces}

\begin{figure}
    \centering
    \includegraphics[width=\linewidth]{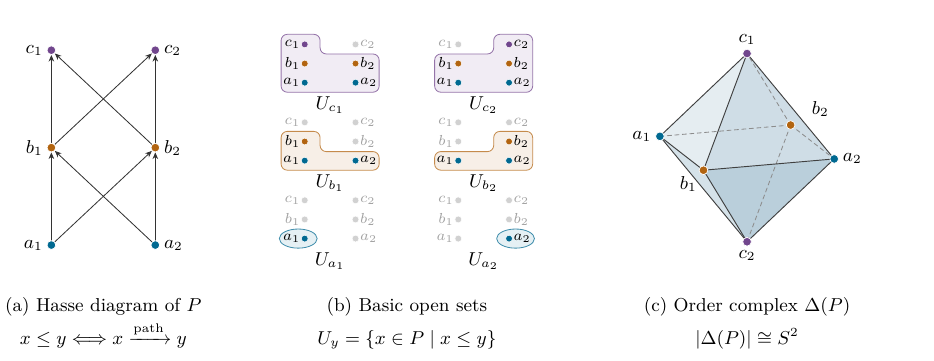}
    \caption{A poset $P$, the basic open sets of its topology, and its order complex.}
    \label{fig:poset-representations}
\end{figure}

A \emph{preordered set}, or \emph{preorder}, $(X,\leq)$ is a set equipped with a reflexive and transitive relation; it is a \emph{partially ordered set}, or \emph{poset}, if the relation is also antisymmetric. These notions are naturally related to finite topological spaces. If $(X,\mathcal{O})$ is a finite topological space and $y\in X$, then $U_y\coloneqq\bigcap_{U\in\mathcal{O}:y\in U}U$ is open and $x\leq y \logeq x\in U_y$ produces a preorder on $X$. Conversely, the downsets $U_y\coloneqq \{x\in X\mid x\leq y\}$ of a finite preorder $(X,\leq)$ form the basis of a topology, and these constructions are mutually inverse; see Figure \ref{fig:poset-representations}. Continuous maps of finite spaces correspond exactly to order-preserving maps. Thus the categories of finite topological spaces and preorders are equivalent. Since the topology is $T_0$, i.e., distinct points can be distinguished by an open set, if and only if the preorder is antisymmetric, the equivalence restricts to the subcategories of finite $T_0$-spaces and posets; see \cite[Ch.~1]{Barmak2011}. Under this correspondence, we identify finite preorders with finite spaces and finite posets with finite $T_0$-spaces. The homotopy and homology groups of a preorder are therefore defined as the homotopy and singular homology groups of the corresponding finite space.

\begin{figure}
    \centering
    \includegraphics[width=\linewidth]{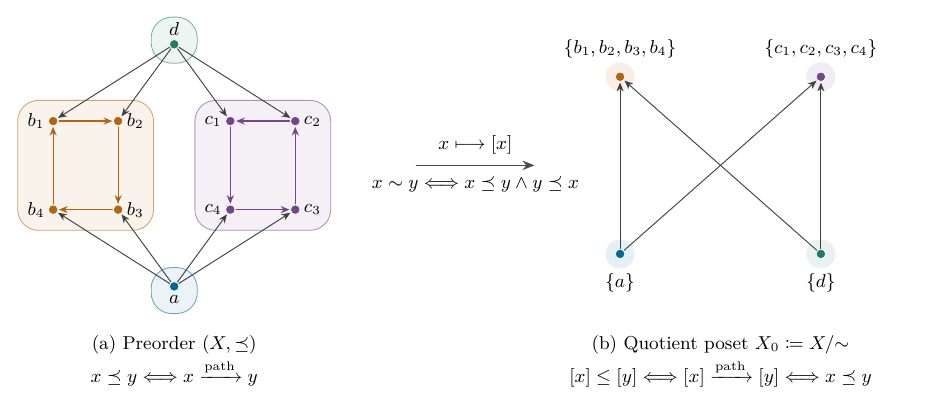}
    \caption{A preorder $X$ and its poset quotient $X_0$.}
    \label{fig:poset-quotient}
\end{figure}

Every preorder $X$ has a poset quotient $X_0\coloneqq X/\sim$, where $x\sim y \logeq x\leq y \land y\leq x$; see Figure \ref{fig:poset-quotient}. Topologically, this is the $T_0$-quotient, and the quotient map $X\to X_0$ is a homotopy equivalence \cite[Prop.\ 1.3.1]{Barmak2011}. For a poset $P$, its \emph{order complex} $\Delta(P)$ is the simplicial complex whose vertices are the elements of $P$ and whose $k$-simplices are the strict chains $x_0<x_1<\cdots <x_k$ in $P$; see Figures \ref{fig:poset-representations} and \ref{fig:comparability-graph}. Its geometric realization $\vert\Delta(P)\vert$ is weakly homotopy equivalent to $P$ through a natural map $\mu_P\colon\vert\Delta(P)\vert \xrightarrow{\simeq} P$ by McCord \cite{McCord1966}.

\subsection{Input representations and computational problems} \label{subsec:computational-problems}

\begin{figure}
    \centering
    \includegraphics[width=\linewidth]{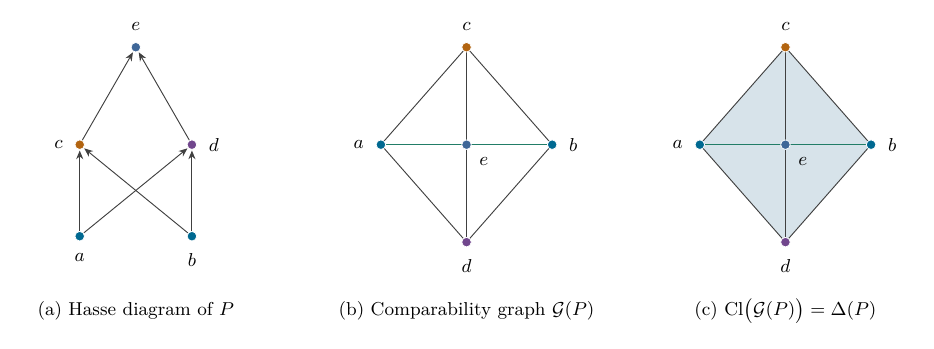}
    \caption{A poset $P$, its comparability graph, and the corresponding clique complex.}
    \label{fig:comparability-graph}
\end{figure}

Given a finite representation $\mathcal{R}(X)$ of a topological space $X$ and a degree $\ell\in\N_0$, we consider the following computational problems: $(\mathbf{HN})$ asks whether $\RH_\ell(X)$ is nonzero, and $(\mathbf{HR})$ asks for its rank. For simply connected $X$ and $\ell\geq 2$, $(\boldsymbol{\pi}\mathbf{N})$ and $(\boldsymbol{\pi}\mathbf{R})$ ask the same questions for $\pi_\ell(X)$. We also consider range versions of the homology problems. Let $S(X)\coloneqq\{i\in\N_0\mid \RH_i(X)\neq 0\}$ be the \emph{homological support}, $\mathrm{HD}(X)\coloneqq\sup S(X)$ the \emph{homological dimension}, and $\mathrm{HC}(X)\coloneqq\inf S(X)$ the \emph{homological connectivity} of $X$. With these notions, $(\mathbf{HC}_{>})$ and $(\mathbf{HD}_{<})$ ask if $\mathrm{HC}(X)>\ell$ and $\mathrm{HD}(X)<\ell$, respectively. For input only $\mathcal{R}(X)$, $(\mathbf{HD})$ asks for $\mathrm{HD}(X)$ and $(\mathbf{HC})$ asks for $\mathrm{HC}(X)$. See Definition \ref{def:computational-problems} for details.

To study these problems for finite topological spaces, we use the following input formats: We represent a finite preorder $X$ by a \emph{relation digraph} $\mathcal{D}(X)$, i.e., a simple directed graph with vertices $X$ such that $x\leq y$ if and only if $y$ is reachable from $x$; see Figure \ref{fig:poset-quotient}. This representation need not be unique. For a finite poset $P$, the unique inclusion-minimal relation digraph is its \emph{Hasse diagram} $\mathcal{H}(P)$, which has an edge $x\to y$ if and only if $y$ \emph{covers} $x$, i.e., $x<y$ and $\nexists z\in P$ with $x<z<y$; see Figures \ref{fig:poset-representations}-\ref{fig:comparability-graph}. A poset $P$ can also be represented by its \emph{comparability graph} $\mathcal{G}(P)$ which is the undirected graph on $P$ that has an edge $\{x,y\}$ if and only if $x<y$ or $y<x$. Since a subset of $P$ is a clique in $\mathcal{G}(P)$ if and only if it is a chain, $\mathrm{Cl}\big(\mathcal{G}(P)\big)=\Delta(P)$, where $\mathrm{Cl}$ denotes the clique complex; see Figure \ref{fig:comparability-graph}. Thus problems about finite $T_0$-spaces can be rephrased as problems for clique complexes of comparability graphs.

\subsection{Related work} \label{subsec:related-work}

For computing poset homology, a straightforward algorithm, described in \cite{BumbyCooperLatch1975}, constructs $\Delta(P)$ and computes its simplicial homology. Once all simplices are explicitly listed, this is a polynomial-time computation. The problem is that the size of the order complex can be exponential in the size of the poset. For example, the order complex of an $N$-element chain is a complete $(N-1)$-simplex and has $2^N-1$ simplices. Morse-theoretic \cite{Minian2012}, spectral-sequence \cite{CianciOttina2017}, and effective-homology \cite{CuevasRozoEtAl2023} methods can substantially reduce the calculation for favorable posets. These methods are valuable in practice, but do not give a polynomial worst-case bound in the size of the input. It is important to note that, for the problems in Section \ref{subsec:computational-problems}, the degree $\ell$ is part of the input. For a fixed $\ell$, the chains needed to form the relevant boundary maps can be constructed in $N^{O(\ell)}$ time. The question is whether the homology of $P$ can be computed without carrying out this expansion. 

The problems $(\mathbf{HN})$ and $(\mathbf{HR})$ have been studied for various compact representations of simplicial complexes. Addressing a question of Kaibel and Pfetsch \cite{KaibelPfetsch2003}, Adamaszek and Stacho proved that $(\mathbf{HN})$ is NP-hard for simplicial complexes given by maximal faces or minimal nonfaces and for clique complexes given by their graphs; the latter remains hard even for co-chordal graphs \cite{AdamaszekStacho2016}. The co-chordal hardness result does not establish hardness for comparability graphs: graphs that are both co-chordal and comparability are co-interval graphs \cite{GilmoreHoffman1964}, for which $(\mathbf{HN})$ can be solved in polynomial time \cite{AdamaszekStacho2012}. 

A problem closely related to the computation of homology is the computation of Euler characteristic. Euler characteristic is known to be \#P-hard for simplicial complexes represented by maximal faces \cite{RouneSaenz2013}. The reductions in~\cite[Sec.~2]{AdamaszekStacho2016} (Lemma \ref{lem:range-representations}) immediately extend this result to complexes given by minimal nonfaces and to clique complexes given by graphs; see also \cite{SchmidhuberLloyd2023} for the clique complex case. Since the Euler characteristic is the alternating sum of the Betti numbers, this implies that also $(\mathbf{HR})$ is \#P-hard in any of these input formats. 

For a finite poset, however, the Euler characteristic can be computed in polynomial time via the Möbius function \cite{Rota1964,Stanley2012}; see \cite{Renders2019} for a proof. This shows that some problems are easy on posets but \#P-hard on compact representations of simplicial complexes and leaves open the possibility that individual homology degrees might admit a similarly efficient algorithm.

\subsection{Contributions} \label{subsec:contributions}

Our central result is a polynomial-time construction of a poset whose weak homotopy type encodes the satisfying assignments of a Boolean formula. Given a CNF formula $\varphi$ on $n\geq 3$ variables, we construct a poset $P_\varphi$ that is weakly equivalent to a bouquet of spheres in dimensions $n-1$ and $n$, with exactly one $(n-1)$-sphere for each satisfying assignment of $\varphi$. Thus $P_\varphi$ is $(n-2)$-connected with reduced homology concentrated in degree $n-1$ and $n$ and the rank of $H_{n-1}(P_\varphi)$ and $\pi_{n-1}(P_\varphi)$ is equal to the number of satisfying assignments of $\varphi$. 

Consequently, for posets given by their Hasse diagrams, the map $\varphi\mapsto(\mathcal{H}(P_\varphi),n-1)$ reduces SAT to $(\mathbf{HN})$ and $(\boldsymbol{\pi}\mathbf{N})$ and \#SAT to $(\mathbf{HR})$ and $(\boldsymbol{\pi}\mathbf{R})$. These reductions also apply to preorders given by relation digraphs, finite spaces given by a basis of the topology, and clique complexes of comparability graphs, since we show that the four input formats are polynomial-time equivalent for each problem. Thus, for all four input formats, $(\mathbf{HN})$ and $(\boldsymbol{\pi}\mathbf{N})$ are NP-hard while $(\mathbf{HR})$ and $(\boldsymbol{\pi}\mathbf{R})$ are \#P-hard, even for $(\ell-1)$-connected spaces. 

This extends Adamaszek and Stacho's NP-hardness result for $(\mathbf{HN})$
to clique complexes of comparability graphs and proves its homotopy analogue $(\boldsymbol{\pi}\mathbf{N})$. Section~\ref{subsec:finite-spaces} also
answers their open questions in~\cite[Sec.~5]{AdamaszekStacho2016}. For
simplicial complexes given by facets or as clique complexes of graphs,
$(\mathbf{HC}_{>})$ and $(\mathbf{HD}_{<})$ are coNP-hard, while
$(\mathbf{HC})$ and $(\mathbf{HD})$ are NP-hard.

Through the broad connections of posets to other mathematical objects we transfer the hardness results for poset homology to a variety of other homological problems. In Section~\ref{subsec:path-directed-flag}, we extend the NP-hardness of deciding nonvanishing and the \#P-hardness of computing rank to path and directed flag homology of digraphs~\cite{GrigoryanLinMuranovYau2020,MuranovJimenez2023,LuetgehetmannGovcSmithLevi2019}. Finally, we consider computational problems for algebraic structures defined on posets, i.e., functors $F\colon P\rightarrow\Vect$. In Section \ref{subsec:algebraic-invariants}, we derive hardness results for cosheaf homology and sheaf cohomology on finite spaces, Betti tables, M\"obius homology, Ext and Tor of poset-indexed functors, and Hochschild cohomology of incidence algebras \cite{Curry2014,Ladkani2008,Webb2007,GerstenhaberSchack1983}.


\section{Encoding satisfiability in poset topology} \label{sec:construction}

For a CNF formula $\varphi$ on $n\geq 3$ variables, we encode its satisfying assignments in the weak homotopy type of a poset $P_\varphi$. The construction has 3 steps: First, we build an assignment poset $A$ such that $H_{n-1}(A)$ has a $\Z$-basis indexed by all variable assignments. Second, for each clause $C_j$, we identify a subposet $B_j\subseteq A$ such that $H_{n-1}(B_j)$ has a basis indexed by the assignments that falsify $C_j$. Third, we attach a poset mapping cone along every $B_j$ that kills the corresponding classes in $H_{n-1}(A)$. Once all cones are attached, the satisfying assignments index a basis of $H_{n-1}(P_\varphi)$. We then determine the weak homotopy type of $P_\varphi$ from its homology using a result in~\cite{CarneroBravoAntolinCamarena2024}. Throughout this section, we use homology with coefficients in $\Z$ and write $\RH$ for reduced homology. To keep the notation light, we leave the dependence on $\varphi$ implicit for intermediate constructions such as $A$ and $B_j$.

\subsection{Input CNF formulas and truth assignments} \label{subsec:input-formulas}

The input for our construction is a Boolean formula in \emph{conjunctive normal form (CNF)}. A Boolean formula is an expression built from \emph{Boolean variables} that can take the value \emph{True} $(\mathsf{T})$ or \emph{False} $(\mathsf{F})$ and the logical operators \emph{And} ($\land$), \emph{Or} ($\lor$), and \emph{Not} ($\neg$). A \emph{literal} is either a variable $x_i$ or its negation $\neg x_i$. A \emph{clause} is a disjunction ($\lor$) of literals and a formula is in conjunctive normal form, if it is a conjunction ($\land$) of clauses. For a reference see \cite{arora2009computational}. 

In the following, we work with an explicitly declared variable set $\{x_1,\ldots,x_n\}$ and a CNF formula $\varphi=C_1\wedge\cdots\wedge C_m$ over these variables. We assume that the literals in each clause $C_j$ are distinct and that no clause contains both $x_i$ and $\neg x_i$. Deleting a repeated literal from a clause or deleting a clause containing both $x_i$ and $\neg x_i$ does not affect the satisfying assignments. An arbitrary CNF formula can be simplified in this manner in polynomial time. 

A \emph{truth assignment} is a map $\alpha\colon \{x_1,\ldots,x_n\}\longrightarrow\{\mathsf{T},\mathsf{F}\}$ or, equivalently, an element $\alpha\in \{\mathsf{T},\mathsf{F}\}^n$. It satisfies a clause $C_j$ if at least one of the literals in $C_j$ evaluates to true, and it satisfies $\varphi$ if it satisfies every clause. Writing $\vert C_j\vert$ for the number of literals in $C_j$, we~set 
\begin{equation} \label{eq:satisfying-assignments}
s(\varphi)\coloneqq\left|\bigl\{\alpha\in \{\mathsf{T},\mathsf{F}\}^n\mid\alpha\text{ satisfies }\varphi\bigr\}\right| \hspace{10pt} \text{and} \hspace{12pt} u(\varphi)\coloneqq \sum_{j=1}^m 2^{n-\vert C_j\vert} - \big(2^n-s(\varphi)\big).
\end{equation}
Here $s(\varphi)$ and $2^n-s(\varphi)$ are the numbers of satisfying and falsifying assignments of $\varphi$. Each clause $C_j$ is falsified by $2^{n-\vert C_j\vert}$ assignments, and $u(\varphi)$ counts repetitions across clauses. The declared variable set is part of the input. A variable that does not occur in any clause is still assigned a truth value and is included when satisfying assignments are counted. W.l.o.g.\ we can assume $n\geq 3$, since adding a variable $y$ together with the unit clause $(y)$ preserves $s(\varphi)$.


\subsection{The assignment poset} \label{subsec:assignment-poset}

\begin{figure}
    \centering
    \includegraphics[width=\linewidth]{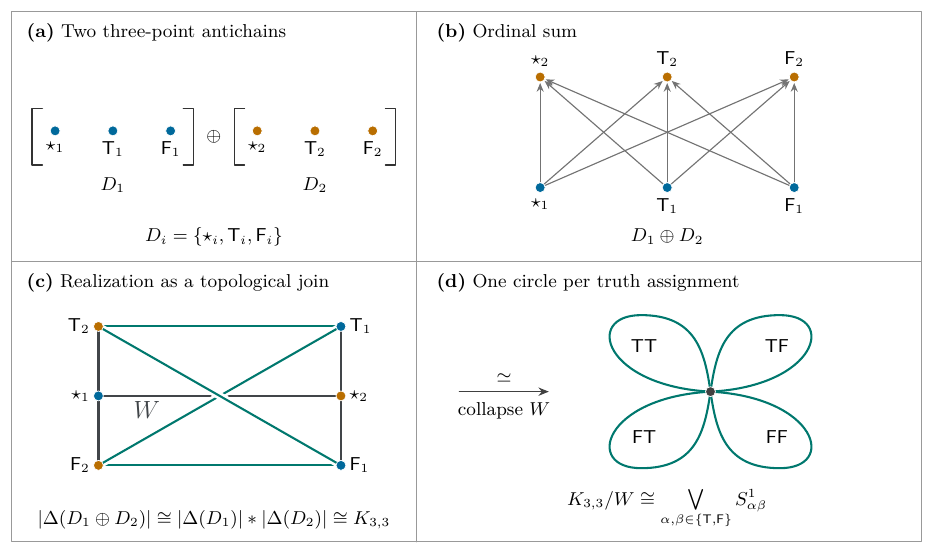}
    \caption{The ordinal sum of two three-point antichains and its geometric realization.}
    \label{fig:ordinal_sum}
\end{figure}

We begin with the construction of the assignment poset. It is based on the following ordinal sum operation on posets, illustrated in Figure \ref{fig:ordinal_sum}.

\begin{definition}[Ordinal sum] \label{def:ordinal-sum}
Let $P_1$ and $P_2$ be posets. Their \emph{ordinal sum} $P_1\oplus P_2$ is the poset on the disjoint union $P_1\sqcup P_2$ that retains the orders on $P_1$ and $P_2$ and has the additional relations $x<y$ for all $x\in P_1$ and $y\in P_2$. For order-preserving maps $f_1\colon P_1\rightarrow Q_1$ and $f_2\colon P_2\rightarrow Q_2$, their ordinal sum is the order-preserving map
\begin{equation*} \label{eq:ordinal-sum-map}
f_1\oplus f_2 \colon P_1\oplus P_2 \longrightarrow Q_1\oplus Q_2, \qquad x \longmapsto f_i(x) \quad \text{for }  x\in P_i.
\end{equation*}
\end{definition}

\begin{definition}[Assignment poset] \label{def:assignment-poset}
Let $\varphi$ be a CNF formula over the variables $\{x_1,\ldots,x_n\}$. For each variable $x_i$, let $D_i\coloneqq \{\star_i,\mathsf{T}_i,\mathsf{F}_i\}$ be a three-point antichain, i.e., a poset where distinct elements are incomparable. The \emph{assignment poset} is the ordinal sum $A\coloneqq D_1\oplus\cdots\oplus D_n$.
\end{definition}

\begin{figure}[h]
\centering
\begin{tikzcd}[arrows={line width=0.35pt, -{Stealth[scale=0.8]}}]
D_4 &[-15pt] \star_4 &[8pt] \mathsf{T}_4 &[8pt] \mathsf{F}_4 \\[25pt]   
D_3 & \star_3 \arrow[u] \arrow[ur] \arrow[urr] & \mathsf{T}_3 \arrow[u] \arrow[ul] \arrow[ur] & \mathsf{F}_3 \arrow[u] \arrow[ul] \arrow[ull] \\[25pt]  
D_2 & \star_2 \arrow[u] \arrow[ur] \arrow[urr] & \mathsf{T}_2 \arrow[u] \arrow[ul] \arrow[ur] & \mathsf{F}_2 \arrow[u] \arrow[ul] \arrow[ull] \\[25pt]  
D_1 & \star_1 \arrow[u] \arrow[ur] \arrow[urr] & \mathsf{T}_1 \arrow[u] \arrow[ul] \arrow[ur] & \mathsf{F}_1 \arrow[u] \arrow[ul] \arrow[ull] 
\end{tikzcd}
\caption{The assignment poset of a formula $\varphi$ over the variables $\{x_1,x_2,x_3,x_4\}$. }
\label{fig:assignment_poset}
\end{figure}
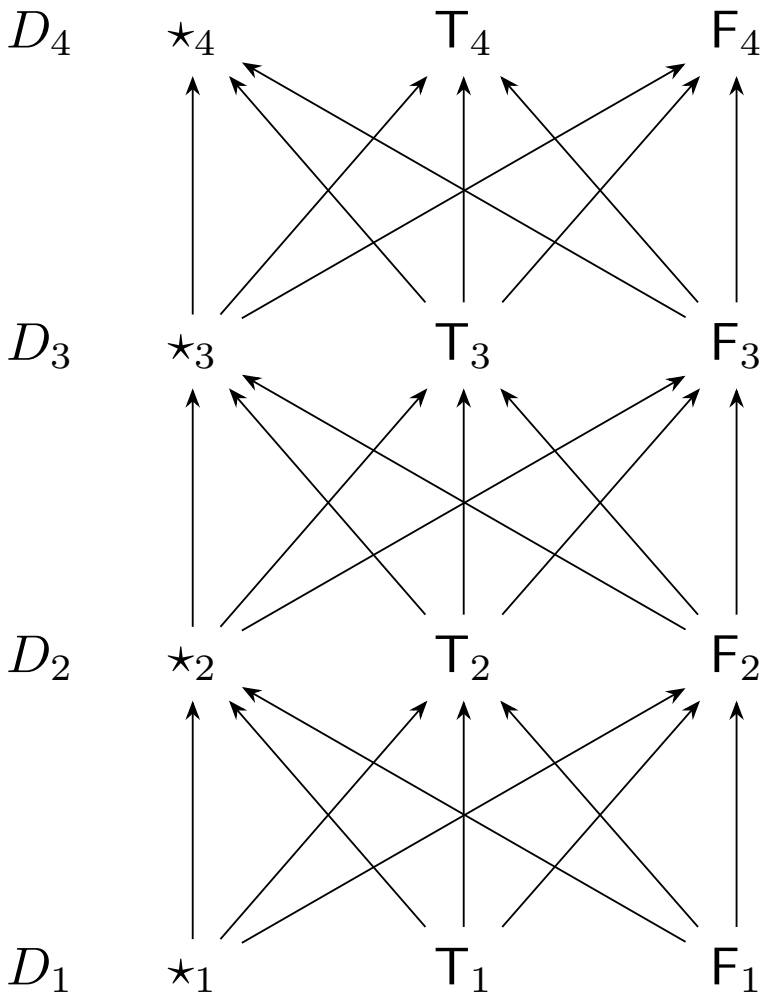

The Hasse diagram of an assignment poset is illustrated in Figure \ref{fig:assignment_poset}. The elements $\mathsf{T}_i$ and $\mathsf{F}_i$ in $D_i$ represent the two possible truth values of $x_i$, while $\star_i$ serves as a common base point. The poset $A$ consists of $n$ successive antichain levels and has $3n$ elements. Every element of $D_i$ is below every element of $D_j$ whenever $i<j$. We now compute the homology of $A$ from the homology of its summands using the following K\"unneth formula for ordinal sums.

\begin{proposition}[K\"unneth formula for ordinal sums] \label{prop:ordinal-kunneth}
Let $f_1\colon P_1\rightarrow Q_1$ and $f_2\colon P_2\rightarrow Q_2$ be order-preserving maps between finite posets. Then there are natural short exact sequences: 
\begin{equation} \label{eq:ordinal-kunneth}
\adjustbox{scale=0.87}{
\begin{tikzcd}
0 \arrow[r] &[-5pt] \underset{i+j=k}{\bigoplus} \RH_i(P_1)\otimes \RH_j(P_2) \arrow[r] \arrow[d,swap,"\underset{i+j=k}{\bigoplus}\RH_i(f_1)\otimes \RH_j(f_2)"] & \RH_{k+1}(P_1\oplus P_2) \arrow[r] \arrow[d,swap,"\RH_{k+1}(f_1\oplus f_2)"] & \underset{i+j=k-1}{\bigoplus} \hspace{-8pt}\mathrm{Tor}_1\big(\RH_i(P_1),\RH_j(P_2)\big) \arrow[r] \arrow[d,swap,"\underset{i+j=k-1}{\bigoplus} \hspace{-8pt}\mathrm{Tor}_1\big(\RH_i(f_1)\text{,}\RH_j(f_2)\big)"] &[-5pt] 0 \\[15pt]
0 \arrow[r] & \underset{i+j=k}{\bigoplus} \RH_i(Q_1)\otimes \RH_j(Q_2) \arrow[r] & \RH_{k+1}(Q_1\oplus Q_2) \arrow[r] & \underset{i+j=k-1}{\bigoplus} \hspace{-8pt}\mathrm{Tor}_1\big(\RH_i(Q_1),\RH_j(Q_2)\big) \arrow[r] & 0
\end{tikzcd}}
\end{equation}
\end{proposition}

\begin{proof}
Taking order complexes sends ordinal sums to simplicial joins in a functorial manner $\Delta(P_1\oplus P_2)=\Delta(P_1)*\Delta(P_2)$; see \cite[Rem.~2.7.2]{Barmak2011}. Geometric realization therefore yields a natural homeomorphism $\vert\Delta(P_1\oplus P_2)\vert\cong\vert\Delta(P_1)\vert*\vert\Delta(P_2)\vert$. The natural K\"unneth formula for joins \cite[Lem.~2.1]{Milnor1956} implies a diagram analogous to \eqref{eq:ordinal-kunneth} on the level of geometric realizations, where $P$ is replaced by $\vert\Delta(P)\vert$ and $\oplus$ by $*$. The natural weak homotopy equivalences $\mu_P\colon\vert\Delta(P)\vert\rightarrow P$ of \cite{McCord1966} then induce natural isomorphisms in homology and imply \eqref{eq:ordinal-kunneth}. 
\end{proof}

\begin{lemma}[Homology of the assignment poset] \label{lem:homology-assignment-poset}
For a CNF formula $\varphi$ on $n$ variables, we~get
\begin{equation*}
\RH_{k}(A)\cong 
\begin{cases}
\Span_\Z\bigl\{e_\alpha \mid \alpha\in\{\mathsf{T},\mathsf{F}\}^n\bigr\}\cong \Z^{2^n} & \text{if}\hspace{8pt} k=n-1, \\[1mm] 0 & \text{if}\hspace{8pt} k\neq n-1.
\end{cases}
\end{equation*}
\end{lemma}

\begin{proof}
If the reduced homology of the posets $P_1$ and $P_2$ in Proposition \ref{prop:ordinal-kunneth} is free abelian and concentrated in degree $a$ and $b$, respectively, then the $\mathrm{Tor}$ terms in \eqref{eq:ordinal-kunneth} vanish and exactness implies $\RH_{a+b+1}(P_1\oplus P_2)\cong \RH_a(P_1)\otimes \RH_b(P_2)$ and $\RH_k(P_1\oplus P_2)=0$ for $k\neq a+b+1$. Since $D_i$ is a discrete space, its only nonzero reduced homology group is $\RH_0(D_i)$ which is free. Therefore, iterated application of the observation above yields
\begin{equation} \label{eq:assignment-homology}
\RH_k(A)\cong
\begin{cases}
\displaystyle \bigotimes_{i=1}^{n}\RH_0(D_i)
& \text{if}\hspace{5pt} k=n-1, \\[3mm] 0 & \text{if}\hspace{5pt} k\neq n-1.
\end{cases}
\end{equation} 
Since $D_i$ consists of three discrete points, $\bigl\{e_i^\mathsf{T}\coloneqq [\mathsf{T}_i]-[\star_i],\ e_i^\mathsf{F} \coloneqq [\mathsf{F}_i]-[\star_i]\bigr\}$ is a basis of $\RH_0(D_i)$ for every $i$. For a truth assignment $\alpha\in\{\mathsf{T},\mathsf{F}\}^n$, set $e_\alpha\coloneqq e_1^{\alpha_1}\otimes\cdots\otimes e_n^{\alpha_n}$. Under the natural identification in \eqref{eq:assignment-homology}, the tensor-products $e_\alpha$ form a basis of $\RH_{n-1}(A)$.
\end{proof}


\subsection{Clause subposets} \label{subsec:clause-subposets}

The assignment poset $A$ encodes all truth assignments of the variables. We now associate with each clause a subposet that selects exactly the assignments that falsify that clause.

\begin{definition}[Clause subposets] \label{def:clause-subposets}
Let $\varphi=C_1\land\cdots\land C_m$ be a CNF formula over $\{x_1,\ldots,x_n\}$. For every clause $C_j$ and every variable $x_i$, define an induced subposet $S_{j,i}$ of $D_i$ by
\begin{equation*} \label{eq:clause-factors}
S_{j,i}\coloneqq
\begin{cases}
\{\star_i,\mathsf{F}_i\} & \text{if $x_i$ occurs in $C_j$}, \\
\{\star_i,\mathsf{T}_i\} & \text{if $\neg x_i$ occurs in $C_j$}, \\
\{\star_i,\mathsf{T}_i,\mathsf{F}_i\} & \text{if neither $x_i$ nor $\neg x_i$ occurs in $C_j$}.
\end{cases}
\end{equation*}
Exactly one of these cases applies, since no clause contains both $x_i$ and $\neg x_i$. The \emph{clause subposet associated with $C_j$} is defined as $B_{j}\coloneqq S_{j,1}\oplus\cdots\oplus S_{j,n}$. It is an induced subposet of $A$, where the inclusion $a_{j}\colon B_{j} \hookrightarrow A$ is the ordinal sum of the summand inclusions $s_{j,i}\colon S_{j,i}\hookrightarrow D_i$.
\end{definition}

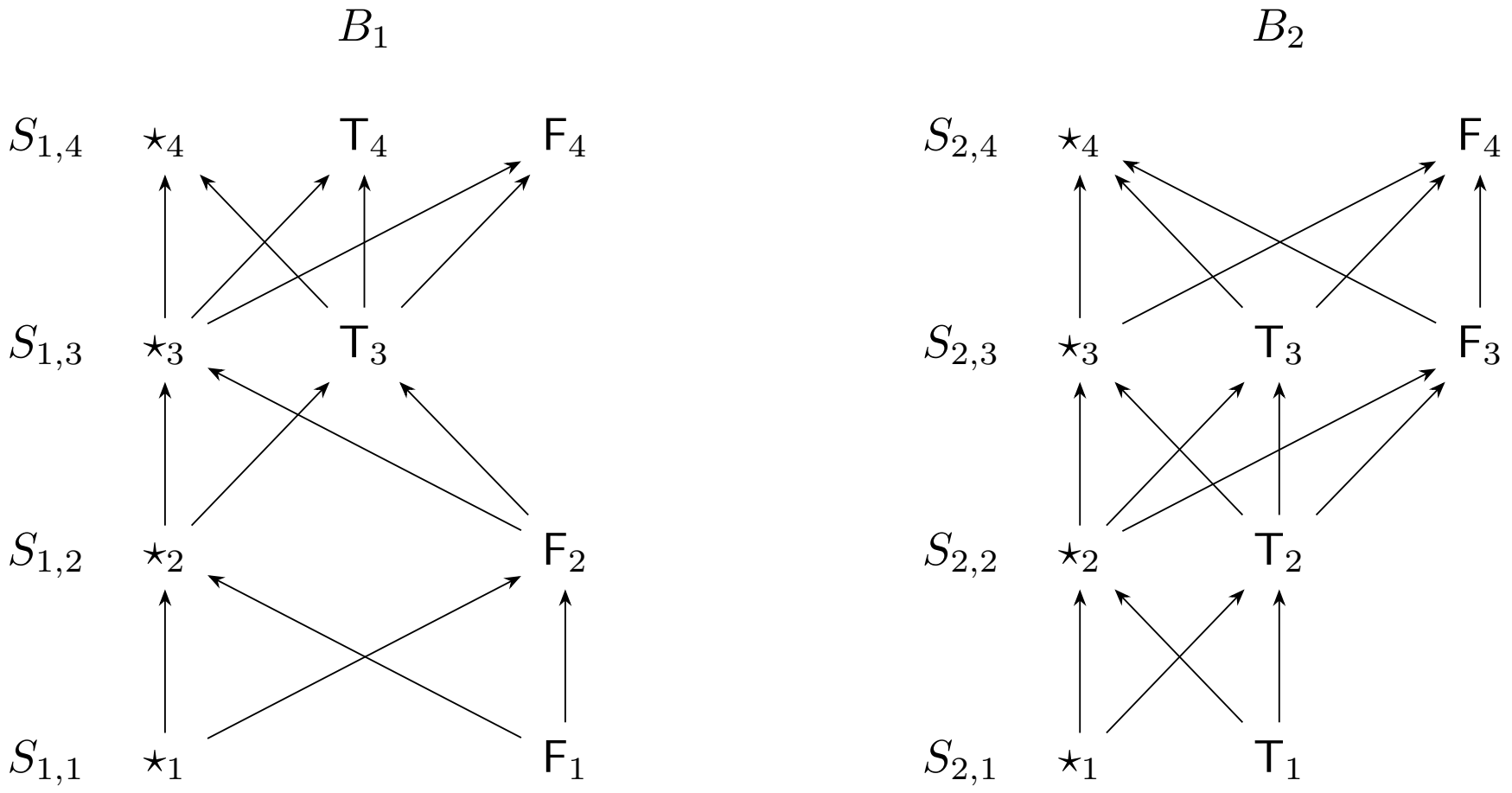
\begin{figure}[h]
\centering
\begin{tikzcd}[arrows={line width=0.35pt, -{Stealth[scale=0.8]}}]
&[-20pt] & B_1 & &[40pt] &[-20pt] & B_2\\[-10pt]
S_{1,4} & \star_4 & \mathsf{T}_4 & \mathsf{F}_4 & S_{2,4} &[-20pt] \star_4 & \phantom{\mathsf{T}_4} & \mathsf{F}_4 \\[10pt]   
S_{1,3} & \star_3 \arrow[u] \arrow[ur] \arrow[urr] & \mathsf{T}_3 \arrow[u] \arrow[ul] \arrow[ur] & \phantom{\mathsf{F}_3} & S_{2,3} & \star_3 \arrow[u] \arrow[urr] & \mathsf{T}_3 \arrow[ul] \arrow[ur] & \mathsf{F}_3 \arrow[u] \arrow[ull] \\[10pt]  
S_{1,2} & \star_2 \arrow[u] \arrow[ur]  & \phantom{\mathsf{T}_2} & \mathsf{F}_2 \arrow[ul] \arrow[ull] & S_{2,2} & \star_2 \arrow[u] \arrow[ur] \arrow[urr] & \mathsf{T}_2 \arrow[u] \arrow[ul] \arrow[ur] & \phantom{\mathsf{F}_2} \\[10pt]  
S_{1,1} & \star_1 \arrow[u] \arrow[urr] & \phantom{\mathsf{T}_1} & \mathsf{F}_1 \arrow[u] \arrow[ull] & S_{2,1} & \star_1 \arrow[u] \arrow[ur] & \mathsf{T}_1 \arrow[u] \arrow[ul] & \phantom{\mathsf{F}_1} 
\end{tikzcd}
\caption{Clause subposets of $\varphi=C_1\land C_2=(x_1\lor x_2 \lor \neg x_3)\land (\neg x_1 \lor \neg x_2 \lor x_4)$.}
\label{fig:clause_subposet}
\end{figure}

Figure \ref{fig:clause_subposet} shows clause subposets of the assignment poset in Figure \ref{fig:assignment_poset}. If $x_i$ or $\neg x_i$ occurs in $C_j$, then $S_{j,i}$ retains $\star_i$ and the truth value that falsifies the literal. Otherwise $S_{j,i}=D_i$.

\begin{lemma}[Homology of clause subposets] \label{lem:clause-image}
For every clause $C_j$, the map induced in homology $\RH_{n-1}(a_j)\colon\RH_{n-1}(B_j)\longrightarrow\RH_{n-1}(A)$ is injective and its image is the free subgroup
\begin{equation} \label{eq:clause-coordinate-subspace}
U_j\coloneqq\Span_\Z\bigl\{e_\alpha \mid \alpha\in\{\mathsf{T},\mathsf{F}\}^n\text{ and }\alpha\text{ falsifies }C_j\bigr\}\subseteq \RH_{n-1}(A).
\end{equation}
\end{lemma}

\begin{proof}
The exact same arguments as in the proof of Lemma \ref{lem:homology-assignment-poset} show that 
\begin{equation} \label{eq:clause-homology-concentration}
\RH_k(B_j)\cong
\begin{cases}
\displaystyle \bigotimes_{i=1}^{n}\RH_0(S_{j,i}) & \text{if}\hspace{5pt} k=n-1,\\[3mm]
0 & \text{if}\hspace{5pt} k\neq n-1 .
\end{cases} 
\end{equation}
Using the basis from the proof of Lemma \ref{lem:homology-assignment-poset}, for the inclusion $s_{j,i}\colon S_{j,i}\hookrightarrow D_i$, we get
\begin{equation} \label{eq:clause-factor-images}
\im\RH_0(s_{j,i})=
\begin{cases}
\Span_\Z\{e_i^\mathsf{F}\} & \text{if $x_i$ occurs in $C_j$}, \\
\Span_\Z\{e_i^\mathsf{T}\} & \text{if $\neg x_i$ occurs in $C_j$}, \\
\Span_\Z\{e_i^\mathsf{T},e_i^\mathsf{F}\} & \text{if neither literal occurs in $C_j$}.
\end{cases}
\end{equation}
Indeed, $\RH_0\big(\{\star_i,\mathsf{F}_i\}\big)$ is generated by $[\mathsf{F}_i]-[\star_i]$, which maps to $e_i^\mathsf{F}$, while $\RH_0\big(\{\star_i,\mathsf{T}_i\}\big)$ is generated by $[\mathsf{T}_i]-[\star_i]$, which maps to $e_i^\mathsf{T}$. If neither $x_i$ nor $\neg x_i$ occurs in $C_j$, then $S_{j,i}=D_i$ and the induced map is the identity. Thus $\RH_0(s_{j,i})$ is injective. Since $a_j=s_{j,1}\oplus\cdots\oplus s_{j,n}$, naturality of \eqref{eq:ordinal-kunneth} identifies $\RH_{n-1}(a_j)$ with $\bigotimes_{i=1}^{n}\RH_0(s_{j,i})$. For morphisms of free abelian groups, the tensor product of injective maps is injective and the image of their tensor product is isomorphic to the tensor product of their images. Hence, $\RH_{n-1}(a_j)$ is injective and
\begin{equation*}
\label{eq:clause-image-tensor-product}
\im\RH_{n-1}(a_j)\cong\bigotimes_{i=1}^{n}\im\RH_0(s_{j,i}).
\end{equation*}
By \eqref{eq:clause-factor-images}, a basis class $e_\alpha=e_1^{\alpha_1}\otimes\cdots\otimes e_n^{\alpha_n}$ of $\RH_{n-1}(A)$ belongs to this image if and only if $\alpha$ falsifies $C_j$. Therefore, $\im\RH_{n-1}(a_j)=U_j$.
\end{proof}


\subsection{Constructing the clause-cone poset} \label{subsec:clause-cones}

The third step of our construction attaches a poset mapping cone for each inclusion of a clause subposet into the assignment poset to factor out assignments that falsify that clause. 

\begin{definition}[Poset mapping cone] \label{def:poset-mapping-cone}
Let $f\colon Q\to P$ be an order-preserving map between finite posets. Let $\widehat{Q}$ be a disjoint copy of $Q$, with $\widehat{q} \sim q$, and let $v$ be a new element. The \emph{poset mapping cone}, denoted $\cone(f)$, is the poset on $P\sqcup\widehat{Q}\sqcup\{v\}$ that retains the orders on $P$ and $\widehat{Q}$ and has the additional relations $\big(\widehat q\leq p \logeq f(q)\leq p\big)$ and $\big(\widehat{q}<v\big)$ for all $p\in P$ and $q\in Q$. The canonical inclusion of the target is denoted by $\lambda_f\colon P\hookrightarrow\cone(f)$. 
\end{definition}

\begin{figure}
    \centering
    \includegraphics[width=\linewidth]{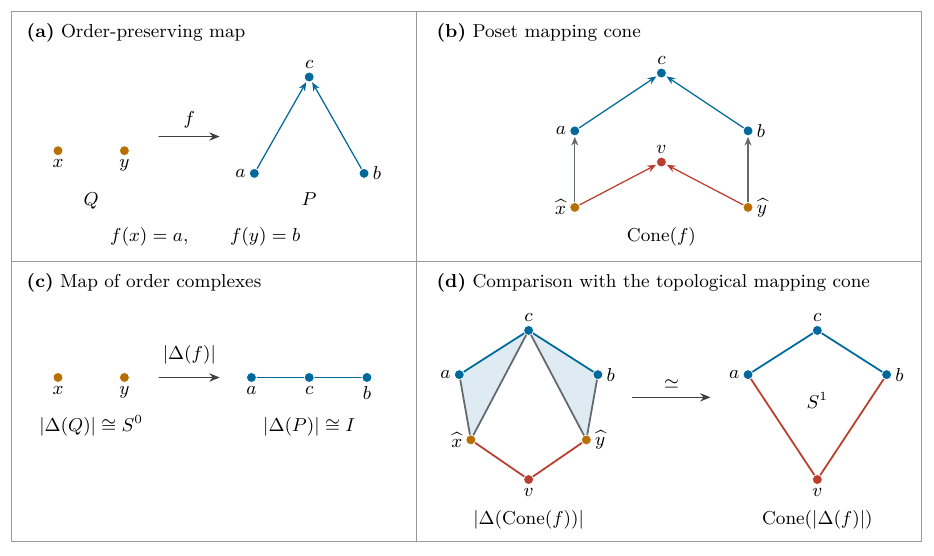}
    \caption{The poset mapping cone and the topological mapping cone of the realizations.}
    \label{fig:poset_mapping_cone}
\end{figure}

\begin{figure}[h]
\centering
\begin{tikzcd}[row sep=1.5em, column sep=2.5em, cells={nodes={inner sep=1.5pt}}, arrows={line width=0.35pt, -{Stealth[scale=0.8]}}]
& & &[-20pt] & & A & \\
& \widehat B_2 & & & \star_4 & \mathsf{T}_4 & \mathsf{F}_4 \\
& \color{red}v & & & & & \\
\widehat{\star}_4 & & \widehat{\mathsf{F}}_4 & & \star_3 & \mathsf{T}_3 & \mathsf{F}_3 \\
& & & & & & \\
\widehat{\star}_3 & \widehat{\mathsf{T}}_3 & \widehat{\mathsf{F}}_3 & & \star_2 & \mathsf{T}_2 & \mathsf{F}_2 \\
& & & & & & \\
\widehat{\star}_2 & \widehat{\mathsf{T}}_2 & & & \star_1 & \mathsf{T}_1 & \mathsf{F}_1 \\
& & & & & & \\
\widehat{\star}_1 & \widehat{\mathsf{T}}_1 & & & & &
\arrow[from=8-5,to=6-5]
\arrow[from=8-5,to=6-6]
\arrow[from=8-5,to=6-7]
\arrow[from=8-6,to=6-5]
\arrow[from=8-6,to=6-6]
\arrow[from=8-6,to=6-7]
\arrow[from=8-7,to=6-5]
\arrow[from=8-7,to=6-6]
\arrow[from=8-7,to=6-7]
\arrow[from=6-5,to=4-5]
\arrow[from=6-5,to=4-6]
\arrow[from=6-5,to=4-7]
\arrow[from=6-6,to=4-5]
\arrow[from=6-6,to=4-6]
\arrow[from=6-6,to=4-7]
\arrow[from=6-7,to=4-5]
\arrow[from=6-7,to=4-6]
\arrow[from=6-7,to=4-7]
\arrow[from=4-5,to=2-5]
\arrow[from=4-5,to=2-6]
\arrow[from=4-5,to=2-7]
\arrow[from=4-6,to=2-5]
\arrow[from=4-6,to=2-6]
\arrow[from=4-6,to=2-7]
\arrow[from=4-7,to=2-5]
\arrow[from=4-7,to=2-6]
\arrow[from=4-7,to=2-7]
\arrow[from=10-1,to=8-1]
\arrow[from=10-1,to=8-2]
\arrow[from=10-2,to=8-1]
\arrow[from=10-2,to=8-2]
\arrow[from=8-1,to=6-1]
\arrow[from=8-1,to=6-2]
\arrow[from=8-1,to=6-3]
\arrow[from=8-2,to=6-1]
\arrow[from=8-2,to=6-2]
\arrow[from=8-2,to=6-3]
\arrow[from=6-1,to=4-1]
\arrow[from=6-1,to=4-3]
\arrow[from=6-2,to=4-1]
\arrow[from=6-2,to=4-3]
\arrow[from=6-3,to=4-1]
\arrow[from=6-3,to=4-3]
\arrow[red,from=4-1,to=3-2]
\arrow[red,from=4-3,to=3-2]
\arrow[blue,from=10-1,to=8-5]
\arrow[blue,from=10-2,to=8-6]
\arrow[blue,from=8-1,to=6-5]
\arrow[blue,from=8-2,to=6-6]
\arrow[blue,from=6-1,to=4-5]
\arrow[blue,from=6-2,to=4-6]
\arrow[blue,from=6-3,to=4-7]
\arrow[blue,from=4-1,to=2-5]
\arrow[blue,from=4-3,to=2-7]
\end{tikzcd}
\caption{The Hasse diagram of $\cone(a_2)$ for the inclusion $a_2\colon B_2\hookrightarrow A$ (Figures \ref{fig:clause_subposet} and \ref{fig:assignment_poset}).}
\label{fig:clause_cone}
\end{figure}
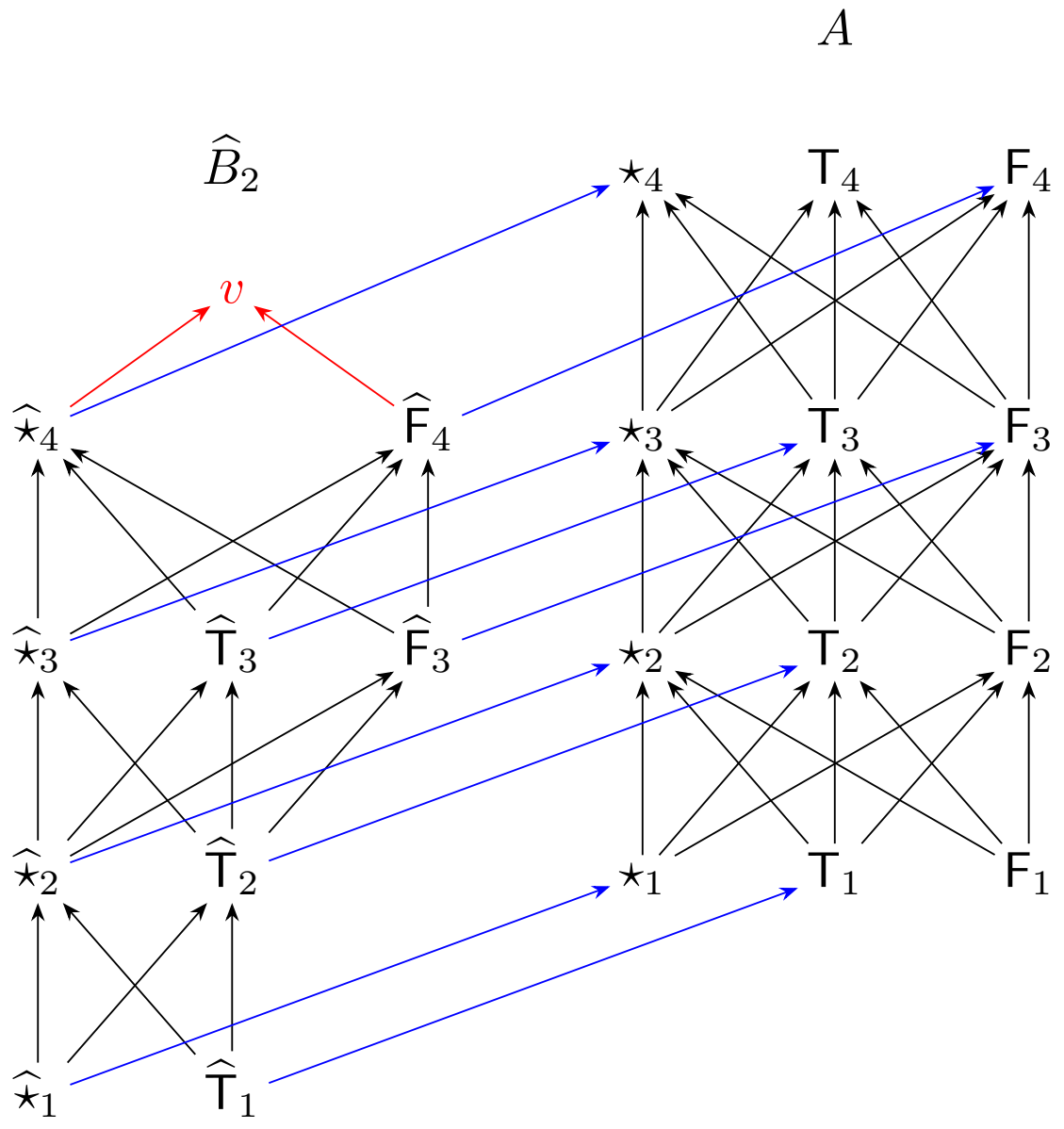

As illustrated in Figure \ref{fig:poset_mapping_cone}, Definition~\ref{def:poset-mapping-cone} is the poset version of the topological mapping cone. Figure~\ref{fig:clause_cone} shows the Hasse diagram of the mapping cone for the clause subposet inclusion $a_2\colon B_2\hookrightarrow A$ (Figures~\ref{fig:clause_subposet} and~\ref{fig:assignment_poset}). We now attach one such mapping cone for every clause. 

\begin{definition}[Clause-cone poset] \label{def:clause-cone-poset}
Let $\varphi=C_1\land\cdots\land C_m$ be a CNF formula on $n$ variables with assignment poset $A$ and clause subposets $B_1,\ldots,B_m$. Set $P_0\coloneqq A$ and $\iota_0\coloneqq\id_A\colon A\rightarrow P_0$. Suppose that $P_{j-1}$ and the inclusion $\iota_{j-1}\colon A\hookrightarrow P_{j-1}$ have been constructed. Define the attaching map for the clause $C_j$ as $f_j\coloneqq\iota_{j-1}\circ a_j\colon B_j \hookrightarrow P_{j-1}$ and $P_{j}\coloneqq\cone(f_j)$. Let $\lambda_j\colon P_{j-1}\hookrightarrow P_{j}$ denote the canonical target inclusion and define $\iota_j\coloneqq\lambda_j\circ\iota_{j-1}\colon A \hookrightarrow P_{j}$. The \emph{clause-cone poset} associated with $\varphi$ is defined as $P_\varphi\coloneqq P_{m}$.
\end{definition}

\begin{lemma}[Polynomial-time construction of the clause-cone poset] \label{lem:reduction-poset-polynomial-construction}
Given a CNF formula $\varphi=C_1\land\cdots\land C_m$ on $n$ variables, the Hasse diagram $\mathcal H(P_\varphi)$ can be constructed in $O(nm+n)$ time and has size $O(mn+n)$. 
\end{lemma}

\begin{proof}
We first construct the assignment poset $A=D_1\oplus\cdots\oplus D_n$. Its Hasse diagram, depicted in Figure \ref{fig:assignment_poset}, has the $3n$ elements of the antichains $D_1,\ldots,D_n$ as vertices. For every $1\leq i<n$, every element of $D_i$ is covered by every element of $D_{i+1}$ and any relation from $D_i$ to $D_j$ with $j>i+1$ factors through $D_{i+1}$. Thus $\mathcal{H}(A)$ has $9(n-1)$ edges and can be constructed in $O(n)$ time. Similarly, for a clause $C_j$, the cover relations of $B_j=S_{j,1}\oplus\cdots\oplus S_{j,n}$ are exactly the relations between consecutive levels. Hence, the Hasse diagram of $B_j$ has at most $3n$ vertices and $9(n-1)$ edges and can be constructed in $O(n)$ time from the literals of $C_j$. 

Suppose that the Hasse diagram of $P_{j-1}$ in Definition \ref{def:clause-cone-poset} has been constructed. The attaching map $f_j\colon B_j\to P_{j-1}$ is the inclusion of $B_j$ into the original copy of $A$ within $P_{j-1}$. To construct the Hasse diagram of $P_{j}=\cone(f_j)$, start with $\mathcal{H}(P_{j-1})\sqcup \mathcal{H}(\widehat{B}_j)\sqcup\{v_j\}$, where $v_j$ is a new apex vertex and $\mathcal{H}(\widehat{B}_j)$ is a disjoint copy of $\mathcal{H}(B_j)$. Let $\widehat{b}^{(j)}$ denote the copied element in $\widehat{B}_j$ corresponding to the original $b\in B_j\subset A$ within $P_{j}$. Then add an edge $\widehat{b}^{(j)}\rightarrow b$ for every $b\in B_j$ and an edge $\widehat{b}^{(j)}\rightarrow v_j$ for every $b\in S_{j,n}$; see Figure \ref{fig:clause_cone}. 

We verify that this yields $\mathcal{H}(P_{j})$. The constructed graph clearly generates all relations within $P_{j-1}$ and $\widehat{B}_j$ and cover relations in $P_{j-1}$ and $\widehat{B}_j$ remain covers in $P_{j}$ because no element of $P_{j-1}$ lies below a newly added element. If $\widehat{b}^{(j)}<p$ for $p\in P_{j-1}$, then $b\leq p$. Hence the edge $\widehat{b}^{(j)}\to b$, followed by a directed path from $b$ to $p$ in $\mathcal{H}(P_{j-1})$, generates this relation. Similarly, every relation $\widehat{b}^{(j)}<v_j$ is generated by a path in $\mathcal{H}(\widehat{B}_j)$ from $\widehat{b}^{(j)}$ to a maximal copied element, followed by its edge to $v_j$. Now suppose $\widehat{b}^{(j)}<z<b$, then either $z$ belongs to $P_{j-1}$, in which case the definition of the mixed order implies $b\leq z<b$, or $z=\widehat{c}^{(j)}$ belongs to $\widehat B_j$, in which case $b<c\leq b$. Both are impossible. Similarly, for $b\in S_{j,n}$, the relations $\widehat{b}^{(j)}<z<v_j$ are impossible since no element of $\widehat{B}_j$ lies above $\widehat{b}^{(j)}$ and no element of $P_{j-1}$ lies below $v_j$. Thus, every added edge corresponds to a cover relation.

The $j$-th attachment adds $|B_j|+1\leq 3n+1$ vertices. It adds at most $9(n-1)$ edges inside $\widehat{B}_j$, at most $3n$ matching edges, and at most three apex edges. In total it adds at most $12n-6$ edges and takes $O(n)$ time. Thus, starting from $A$, after $m$ attachments we obtain
\begin{equation*}
\lvert V\big(\mathcal{H}(P_\varphi)\big)\rvert \leq 3n+m(3n+1)\ , \quad  \lvert E\big(\mathcal{H}(P_\varphi)\big)\rvert\leq 9(n-1)+m(12n-6) ,
\end{equation*}
Therefore $\mathcal{H}(P_\varphi)$ can be constructed in $O(nm+n)$ time and has size $O(nm+n)$. 
\end{proof}


\subsection{Homology of the clause-cone poset} \label{subsec:clause-cone-homology}

We now compute the homology of the clause-cone poset using the following poset analogue of the long exact sequence of the topological mapping-cone.

\begin{proposition}[Mapping-cone long exact sequence] \label{prop:poset-mapping-cone-sequence}
Let $f\colon Q\to P$ be an order-preserving map between finite posets. There is a natural long exact sequence in reduced poset homology
\begin{equation} \label{eq:poset-cone-les}
\begin{tikzcd}
\cdots \arrow[r] & \RH_k(Q) \arrow[r,"\RH_k(f)"] &[5pt] \RH_k(P) \arrow[r,"\RH_k(\lambda_f)"] &[7pt] \RH_k\big(\cone(f)\big) \arrow[r] & \RH_{k-1}(Q) \arrow[r] & \cdots
\end{tikzcd} .
\end{equation}
\end{proposition}

\begin{proof}
By \cite[Def.~2.1]{FernandezMinian2016}, the poset $\cone(f)$ of Definition~\ref{def:poset-mapping-cone} is the non-Hausdorff homotopy colimit of the span forming the front face of \eqref{eq:mapping-cone-comparison-cube}. Applying geometric realization of order complexes yields the span forming the back face of \eqref{eq:mapping-cone-comparison-cube}. The homotopy colimit of this span is the topological $\cone(\vert\Delta(f)\vert)$. By \cite[Thm.~3.1]{FernandezMinian2016}, the McCord maps $\mu$ \cite{McCord1966} induce a compatible weak homotopy equivalence $\widehat{\mu}_f$ between these two homotopy colimits.
\begin{equation} \label{eq:mapping-cone-comparison-cube}
\begin{tikzcd}[every label/.append style = {font = \small}]
\vert\Delta(Q)\vert \arrow[rr, "\vert\Delta(f)\vert"] \arrow[dd] \arrow[dr, "\mu_Q"'] && \vert\Delta(P)\vert \arrow[dd, "\iota_f"{yshift=-10pt}] \arrow[dr, "\mu_P"] \\
& Q \arrow[rr, crossing over, "f"{xshift=-13pt}] \arrow[dd, crossing over] && P \arrow[dd, "\lambda_f"] \\ \vert\Delta(v)\vert \arrow[rr] \arrow[dr, "\mu_{v}"'] && \cone(\vert\Delta(f)\vert) \arrow[dr, "\widehat{\mu}_f"] \\
& v \arrow[rr] && \cone(f)
\end{tikzcd}
\end{equation}
The cofiber sequence $\vert\Delta(Q)\vert\xlongrightarrow{\vert\Delta(f)\vert}\vert\Delta(P)\vert\xlongrightarrow{\iota_f} \cone\big(\vert\Delta(f)\vert\big)$ induces the long exact sequence in the upper row of the following diagram (see \cite[Thm.~4.6.4, Prop.~10.4.7]{tomDieck2008})
\begin{equation*} \label{eq:poset-cone-les-top}
\adjustbox{scale=0.85}{
\begin{tikzcd}
\cdots \arrow[r] &[-5pt] \RH_k(\vert\Delta(Q)\vert) \arrow[r,"\RH_k(\vert\Delta(f)\vert)"{yshift=3pt}] \arrow[d,"\RH_k(\mu_Q)","\cong"'] &[15pt] \RH_k(\vert\Delta(P)\vert) \arrow[r,"\RH_k(\iota_f)"{yshift=3pt}] \arrow[d,"\RH_k(\mu_P)","\cong"'] &[20pt] \RH_k\big(\cone(\vert\Delta(f)\vert)\big) \arrow[r,"\partial_k"{yshift=3pt}] \arrow[d,"\RH_k(\widehat{\mu}_f)","\cong"'] & \RH_{k-1}(\vert\Delta(Q)\vert) \arrow[r] \arrow[d,"\RH_{k-1}(\mu_Q)","\cong"'] &[-5pt]  \cdots \\[10pt]
\cdots \arrow[r] & \RH_k(Q) \arrow[r,swap,"\RH_k(f)"{yshift=-3pt}] & \RH_k(P) \arrow[r,swap,"\RH_k(\lambda_f)"{yshift=-3pt}] & \RH_k\big(\cone(f)\big) \arrow[r,swap,"\RH_{k-1}(\mu_Q)\circ \partial_k\circ \big(\RH_k(\widehat{\mu}_f)\big)^{-1}"{yshift=-5pt}] & \RH_{k-1}(Q) \arrow[r] & \cdots
\end{tikzcd}} .
\end{equation*}
Since the maps $\mu$ are weak homotopy equivalences and \eqref{eq:mapping-cone-comparison-cube} commutes up to homotopy, the diagram commutes which implies exactness of \eqref{eq:poset-cone-les}.
\end{proof}

\begin{lemma} \label{lem:clause-induction}
For $0\leq j\leq m$, the induced map $\RH_{n-1}(\iota_j)\colon \RH_{n-1}(A)\longrightarrow\RH_{n-1}(P_{j})$
is surjective and, for $U_j$ as in Lemma \ref{lem:clause-image} \eqref{eq:clause-coordinate-subspace}, 
\begin{equation} \label{eq:intermediate-quotient}
\ker\RH_{n-1}(\iota_j)=U_1+\cdots+U_j \subseteq \RH_{n-1}(A).
\end{equation}
\end{lemma}

\begin{proof}
For $j\geq 1$, the long exact sequence \eqref{eq:poset-cone-les} for $B_j \xhookrightarrow{f_j} P_{j-1} \xhookrightarrow{\lambda_j} P_{j}$ in degree $n-1$ implies $\ker\RH_{n-1}(\lambda_j)=\im\RH_{n-1}(f_j)$. Moreover, since $\RH_{n-2}(B_j)=0$ by \eqref{eq:clause-homology-concentration}, $\RH_{n-1}(\lambda_j)$ is surjective.

We now proceed by induction on $j$. For $j=0$, Definition \ref{def:clause-cone-poset} yields $\iota_0=\id_A$. Thus $\RH_{n-1}(\iota_0)$ is surjective and $\ker\RH_{n-1}(\iota_0)=0$ (the empty sum). Suppose that the assertion holds for $j-1$. Functoriality and Lemma \ref{lem:clause-image} yield
\begin{equation*}
\im\RH_{n-1}(f_j)=\im\RH_{n-1}(\iota_{j-1}\circ a_j)=\im\left[\RH_{n-1}(\iota_{j-1})\circ \RH_{n-1}(a_j)\right]=\RH_{n-1}(\iota_{j-1})(U_j).
\end{equation*}
Since $\RH_{n-1}(\iota_j)=\RH_{n-1}(\lambda_j\circ\iota_{j-1})=\RH_{n-1}(\lambda_j)\circ\RH_{n-1}(\iota_{j-1})$, we obtain that
\begin{equation*} \label{eq:kernel-induction}
\begin{aligned}
\ker\RH_{n-1}(\iota_j)&=\RH_{n-1}(\iota_{j-1})^{-1}\bigl(\ker\RH_{n-1}(\lambda_j)\bigr) \\
&=\RH_{n-1}(\iota_{j-1})^{-1}\bigl(\RH_{n-1}(\iota_{j-1})(U_j)\bigr) \\
&= U_j+\ker\RH_{n-1}(\iota_{j-1}) \\
&=U_1+\cdots+U_j,
\end{aligned}
\end{equation*}
and that $\RH_{n-1}(\iota_j)$ is surjective as a composition of surjective maps.
\end{proof}

\begin{lemma} \label{lem:homological-concentration}
For every $0\leq j\leq m$, $\RH_n(P_{j})$ is free and $\RH_k(P_{j})=0$ for all $k\neq n-1,n$.
\end{lemma}

\begin{proof}
We proceed by induction on $j$. For $j=0$, we have $P_{0}=A$ and Lemma~\ref{lem:homology-assignment-poset} implies both claims. Suppose that the assertion holds for $P_{j-1}$. By \eqref{eq:clause-homology-concentration}, $\RH_k(B_j)=\RH_{k-1}(B_j)=0$ for $k\neq n-1,n$. Thus the long exact sequence \eqref{eq:poset-cone-les} for $B_j \xhookrightarrow{f_j} P_{j-1} \xhookrightarrow{\lambda_j} P_{j}$ yields $\RH_k(P_{j})\cong \RH_k(P_{j-1})=0$. The same long exact sequence in degree $n$ yields a short exact sequence 
\begin{equation} \label{eq:short-exact-sequence-freeness}
\begin{tikzcd}
0 \arrow[r] & \RH_n(P_{j-1}) \arrow[r] & \RH_n(P_{j}) \arrow[r] & \ker \RH_{n-1}(f_j) \arrow[r] & 0 .
\end{tikzcd}
\end{equation}
Since $\ker \RH_{n-1}(f_j)$ is free as a subgroup of the free abelian group $\RH_{n-1}(B_j)$ (Lemma \ref{lem:clause-image}), \eqref{eq:short-exact-sequence-freeness} splits and $\RH_n(P_{j})\cong \RH_n(P_{j-1})\oplus \ker \RH_{n-1}(f_j)$ is free as a sum of free groups.
\end{proof}

\begin{proposition}[Homology of the clause-cone poset]\label{prop:homology-clause-cone-poset}
Let $\varphi=C_1\wedge\cdots\wedge C_m$ be a CNF formula on $n$ variables. Then, for $s(\varphi)$ and $u(\varphi)$ as in \eqref{eq:satisfying-assignments}, we have
\begin{equation} \label{eq:complete-homology-clause-cone}
\RH_k(P_\varphi)\cong
\begin{cases}
\Z^{s(\varphi)} & \text{if}\hspace{5pt} k=n-1, \\
\Z^{u(\varphi)} & \text{if}\hspace{5pt} k=n, \\
0 & \text{otherwise}.
\end{cases}
\end{equation}
\end{proposition}

\begin{proof}
According to Lemma \ref{lem:homology-assignment-poset}, the classes $e_\alpha$ form a basis of $\RH_{n-1}(A)$. By Lemma~\ref{lem:clause-induction},
\begin{equation*}
\RH_{n-1}(P_\varphi)\cong \im\RH_{n-1}(\iota_m)\cong \RH_{n-1}(A)/\ker\RH_{n-1}(\iota_m) \cong \RH_{n-1}(A)/(U_1+\cdots+U_m).
\end{equation*}
Each $U_j$, as defined in \eqref{eq:clause-coordinate-subspace}, is spanned by the assignment classes $e_\alpha$ for which $\alpha$ falsifies $C_j$. Thus, the sum $U_1+\cdots+U_m$ is the free subgroup spanned by all nonsatisfying assignments and the quotient is the free group $\Z^{s(\varphi)}$ spanned by the $s(\varphi)$ satisfying assignment classes.  By Lemma~\ref{lem:homological-concentration}, $\RH_k(P_\varphi)=0$ for $k\neq n-1,n$. For $1\leq j\leq m$, the long exact sequence \eqref{eq:poset-cone-les} for $B_j \xhookrightarrow{} P_{j-1} \xhookrightarrow{} P_{j}$ yields $\widetilde{\chi}(P_j)=\widetilde{\chi}(P_{j-1})-\widetilde{\chi}(B_j)$ in reduced Euler characteristic. Recursive application of this formula with $P_0=A$ and $P_m=P_\varphi$ together with Lemmas~\ref{lem:homology-assignment-poset} and~\ref{lem:clause-image} implies
\begin{equation*} \label{eq:euler-characteristic-two-degrees}
\widetilde{\chi}(P_\varphi)=\widetilde{\chi}(A)-\sum_{j=1}^m \widetilde{\chi}(B_j)=(-1)^{n-1}\Big(2^n-\sum_{j=1}^m 2^{n-\vert C_j\vert}\Big)=(-1)^{n-1}s(\varphi)+(-1)^n\rank\RH_n(P_\varphi).
\end{equation*}
Since $\RH_n(P_\varphi)$ is free by Lemma~\ref{lem:homological-concentration}, we obtain $\RH_n(P_\varphi)\cong \Z^{u(\varphi)}$ with $u(\varphi)$ as in \eqref{eq:satisfying-assignments}.
\end{proof}


\subsection{Homotopy type of the clause-cone poset} \label{subsec:homotopy-type}

We now show that the clause-cone poset has the weak homotopy type of a bouquet of spheres using the following result \cite[Thm.~1 and 2]{CarneroBravoAntolinCamarena2024}. Here $\simeq$ denotes weak homotopy equivalence.

\begin{theorem}[\cite{CarneroBravoAntolinCamarena2024}] \label{thm:homology-to-homotopy}
Let $X$ be a simply connected CW-complex, $a,b\in\N_0$, and $d\geq 2$, then
\begin{equation*}
\RH_k(X)\cong \begin{cases}\Z^a & \text{if}\hspace{5pt} k=d, \\ \Z^b & \text{if}\hspace{5pt} k=d+1, \\ 0 &  \text{otherwise}, \end{cases} \qquad \implies \qquad X\simeq \left(\underset{a}{\bigvee}S^{d}\right) \vee \left(\underset{b}{\bigvee}S^{d+1}\right) .
\end{equation*}
\end{theorem}

To apply Theorem \ref{thm:homology-to-homotopy} to $\vert \Delta(P_\varphi)\vert\simeq P_\varphi$, we show that $P_\varphi$ is simply connected.

\begin{proposition} \label{prop:homotopy-groups}
For a CNF formula $\varphi$ on $n\geq 3$ variables, $P_\varphi$ is path-connected and 
\begin{equation} \label{eq:homotopy-groups}
 \pi_k(P_\varphi)\cong \begin{cases} 0 & \text{if}\hspace{5pt} 1\leq k\leq n-2, \\ \Z^{s(\varphi)} & \text{if}\hspace{5pt} k=n-1. \end{cases}
\end{equation}
\end{proposition}

\begin{proof}
For every finite poset $P$ and every $x\in P$, the basic open set $P_{\leq x}=\{p\in P\mid p\leq x\}$ is contractible because it has a maximum \cite[Rem.~1.2.8]{Barmak2011}. Moreover, $P$ is path-connected if and only if it has a connected Hasse diagram \cite[Prop.~1.2.4]{Barmak2011}. By definition of the assignment poset $A$, for all $x\neq y\in D_n=\{\star_n,\mathsf{T}_n,\mathsf{F}_n\}$, we have $A_{\leq x}=D_1\oplus\cdots\oplus D_{n-1}\oplus \{x\}$ and $A_{\leq x}\cap A_{\leq y}=D_1\oplus\cdots\oplus D_{n-1}$. Hence $A_{\leq \star_n}$ and $A_{\leq \mathsf{T}_n}$ are simply connected and $A_{\leq \star_n}\cap A_{\leq \mathsf{T}_n}$ is non-empty and path-connected. Van Kampen's theorem \cite[Thm.~2.6.2]{tomDieck2008} implies that $A_{\leq \star_n}\cup A_{\leq \mathsf{T}_n}=D_1\oplus\cdots\oplus D_{n-1}\oplus \{\star_n,\mathsf{T}_n\}$ is simply connected. The same argument implies that $A=(A_{\leq \star_n}\cup A_{\leq \mathsf{T}_n})\cup A_{\leq \mathsf{F}_n}$ is simply connected.

The poset $P_\varphi=P_{m}$ is constructed inductively from $P_{0}=A$ via $P_{j}\coloneqq\cone(f_j)$ for $f_j\colon B_j \hookrightarrow P_{j-1}$. For path-connected spaces the fundamental group of a mapping cone satisfies $\pi_1\big(\cone(f_j)\big)\cong \pi_1\big(P_{j-1}\big) / N$, where $N$ denotes the normal subgroup generated by $\im \pi_1(f_j)$; \cite[Ex.~2.8.11]{tomDieck2008} and \eqref{eq:mapping-cone-comparison-cube}. Since $B_j$ and $P_{j-1}$ are path-connected, $\pi_1\big(\cone(f_j)\big)$ is trivial if $\pi_1(P_{j-1})$ is trivial and the claim follows by induction. The Hurewicz theorem then implies $\pi_{k}(P_\varphi)\cong H_{k}(P_\varphi)$ for $1\leq k\leq n-1$ \cite[Cor.~20.1.2]{tomDieck2008} and \eqref{eq:homotopy-groups} follows from \eqref{eq:complete-homology-clause-cone}.
\end{proof}

\begin{theorem}[Weak homotopy type of the clause-cone poset] \label{thm:main}
Let $\varphi=C_1\land\cdots \land C_m$ be a CNF formula on $n\geq 3$ variables, with $s(\varphi)$ and $u(\varphi)$ as in \eqref{eq:satisfying-assignments}. Then its clause-cone poset $P_\varphi$ is of size $O(mn+n)$, can be constructed in $O(nm+n)$ time, and
\begin{equation*} \label{eq:wedge-homotopy-type}
P_\varphi\simeq \left(\underset{s(\varphi)}{\bigvee}S^{n-1}\right) \vee \left(\underset{u(\varphi)}{\bigvee}S^n\right) .
\end{equation*}
\end{theorem}

\begin{proof}
This follows from Lemma~\ref{lem:reduction-poset-polynomial-construction}, $P_\varphi\simeq\vert\Delta(P_\varphi)\vert$, Propositions~\ref{prop:homology-clause-cone-poset}, \ref{prop:homotopy-groups}, and Theorem~\ref{thm:homology-to-homotopy}.
\end{proof}


\section{Consequences for computational complexity} \label{sec:consequences}

We now use Theorem~\ref{thm:main} to reduce SAT to problems about invariants of finite spaces, digraphs, and algebraic structures. A \emph{polynomial-time reduction} from a decision problem $\mathcal{A}$ to a decision problem $\mathcal{B}$ is a polynomial-time computable map $f$ such that $x\in\mathcal{A}$ ($x$ is true) if and only if $f(x)\in\mathcal{B}$ ($f(x)$ is true). For function problems $F$ and $G$, a \emph{value-preserving polynomial-time reduction} is a polynomial-time computable map $f$ such that $F(x)=G(f(x))$ for every input $x$. If a problem $\mathcal{A}$ is NP-hard (or \#P-hard) and reduces to a problem $\mathcal{B}$, then also $\mathcal{B}$ is NP-hard (or \#P-hard). The decision problem SAT asks whether a given CNF formula (Section \ref{subsec:input-formulas}) has a satisfying assignment and is NP-complete \cite{Cook1971}. Its counting version, \#SAT, asks for the number of satisfying assignments and is \#P-complete~\cite{Valiant1979}. See \cite{arora2009computational} for a general reference. 

\subsection{Topological invariants of finite spaces and simplicial complexes} \label{subsec:finite-spaces}

We prove hardness results for the following computational problems and input representations. For an integral domain $R$ and a space $X$, we define its homological dimension and connectivity by $\mathrm{HD}(X;R)\coloneqq\sup\{i\in\N_0\mid \RH_i(X;R)\neq 0\}$ and $\mathrm{HC}(X;R)\coloneqq\inf\{i\in\N_0\mid\RH_i(X;R)\neq 0\}$.

\begin{definition}[Computational problems] \label{def:computational-problems}
Let $\mathcal{R}(X)$ be a representation of a space $X$, $R$ an integral domain, and $\ell\in\N_0$. Given the input $(\mathcal{R}(X),\ell)$, we consider the problems:
\begin{itemize}
    \item $(\mathbf{HN})$ homology nonvanishing: decide if $\RH_\ell(X;R)\neq 0$.
    \item $(\mathbf{HR})$ homology rank: compute $\rank_R \RH_\ell(X;R)$.
    \item $(\boldsymbol{\pi}\mathbf{N})$  homotopy nonvanishing: for simply connected $X$ and $\ell\geq 2$, decide if $\pi_\ell(X)\neq 0$.
    \item $(\boldsymbol{\pi}\mathbf{R})$ homotopy rank: for simply connected $X$ and $\ell\geq 2$, compute $\rank_\Z\pi_\ell(X)$.
    \item $(\mathbf{HC}_{>})$ lower homology vanishing: decide if $\mathrm{HC}(X;R)>\ell$.
    \item $(\mathbf{HD}_{<})$ upper homology vanishing: decide if $\mathrm{HD}(X;R)<\ell$.
    \item $(\mathbf{HC})$ homological connectivity: for input only $\mathcal{R}(X)$, compute $\mathrm{HC}(X;R)$.
    \item $(\mathbf{HD})$ homological dimension: for input only $\mathcal{R}(X)$, compute $\mathrm{HD}(X;R)$.
\end{itemize}
\end{definition}

\begin{definition}[Input representations of topological spaces] \label{def:input-representations}
We consider:
\begin{enumerate}
    \item $\big(X,\mathcal{D}(X)\big)$, where $\mathcal{D}(X)$ is a relation digraph of a finite preorder $X$.
    \item $\big(Y,\mathcal{B}(Y)\big)$, where $\mathcal{B}(Y)$ lists a basis for the topology of a finite space $Y$.
    \item $\big(P,\mathcal{H}(P)\big)$, where $\mathcal{H}(P)$ is the Hasse diagram of a finite poset $P$.
    \item $\big(\vert\mathrm{Cl}(G)\vert,G\big)$, where $\mathrm{Cl}(G)$ is the clique complex of a finite graph $G$.
    \item $\big(\vert K\vert,\mathcal{M}(K)\big)$, where $\mathcal{M}(K)$ are the maximal faces of a simplicial complex $K$.
\end{enumerate}
\end{definition}

\begin{lemma} \label{lem:input-conversion}
The representations 1-4 in Definition \ref{def:input-representations}, with 4 restricted to comparability graphs, can be converted into each other in polynomial time while preserving the weak homotopy type of the space they present.
\end{lemma}

\begin{proof}
Given $\mathcal{D}(X)$, compute the canonical basis $\mathcal{B}(X)\coloneqq\{U_y\vert y\in X\}$, where $U_y=\{x\in X\vert x\leq y\}$ are the vertices that can reach $y$ in $\mathcal{D}(X)$. Given $\mathcal{B}(Y)=\{B_1,\ldots,B_s\}$, construct $\mathcal{D}(Y)$ with vertex set $\bigcup_{i=1}^s B_i$ and an edge $x\to y$ if and only if $x\neq y$ and $\forall\ 1\leq i\leq s\colon\ y\in B_i\implies x\in B_i$. By the standard correspondence of preorders and finite spaces, these representations present the same space \cite{Barmak2011}. The graph $\mathcal{H}(P)$ is already a relation digraph of a preorder. Given $\mathcal{D}(X)$, construct $\mathcal{H}(X_0)$ by computing the condensation digraph of $\mathcal{D}(X)$ \cite{Tarjan1972}, i.e., contract strongly connected components \cite[Ch.~16]{Harary1969}, and then compute the transitive reduction \cite{AhoGareyUllman1972}. Then $\mathcal{H}(X_0)$ represents the $T_0$ quotient of $X$ which has the same weak homotopy type \cite[Prop.~1.3.1]{Barmak2011}. Given $\mathcal{H}(P)$, we obtain the comparability graph $\mathcal{G}(P)$ by computing the transitive closure \cite{Warshall1962}, and forgetting the orientation. Finally, given a comparability graph $G$, compute a transitive orientation  \cite{McConnellSpinrad1999} and take the transitive reduction. The order complex of any transitive orientation of $G$ is equivalent to $\mathrm{Cl}(G)$. All these conversions can be computed in polynomial time. 
\end{proof}

\begin{theorem} \label{thm:hardness-finite-spaces}
For inputs $(\mathcal{R}(X),\ell)$ in formats~1--4 of Definition~\ref{def:input-representations} (with format~4 restricted to comparability graphs), $(\mathbf{HN})$ and $(\boldsymbol{\pi}\mathbf{N})$ are NP-hard and $(\mathbf{HR})$ and $(\boldsymbol{\pi}\mathbf{R})$ are \#P-hard, even when $X$ is $(\ell-1)$-connected.
\end{theorem}

\begin{proof}
By Theorem \ref{thm:main}, for $n\geq 3$ variables, $P_\varphi$ is $(n-2)$-connected and the map $\varphi\mapsto \big(\mathcal{H}(P_\varphi),n-1\big)$ is a polynomial-time reduction from SAT to $(\mathbf{HN})$ and $(\boldsymbol{\pi}\mathbf{N})$ for input format 3 in Definition \ref{def:input-representations}; see \cite[pp.~253, 256]{tomDieck2008} for homology of bouquets of spheres with coefficients in $R$. This proves the NP-hardness of these problems. Simultaneously, it is a polynomial-time reduction from \#SAT to $(\mathbf{HR})$ and $(\boldsymbol{\pi}\mathbf{R})$ proving their \#P-hardness. By Lemma \ref{lem:input-conversion} the problems for these four input representations are polynomial-time equivalent.
\end{proof}

Next, we resolve Adamaszek and Stacho's open problems $(\mathbf{HC}_{>})$ and $(\mathbf{HD}_{<})$ \cite[Sec.~5]{AdamaszekStacho2016} using their following conversions between facet lists and graphs encoding clique complexes.

\begin{lemma}[\cite{AdamaszekStacho2016}]\label{lem:range-representations}
Let $R$ be an integral domain. 
\begin{alphaenumerate}
\item For a noncomplete graph $G$ on $r\ge3$ vertices the facets of the Alexander dual $\mathrm{Cl}(G)^*$ on $V(G)$ can be computed in polynomial-time and $\RH_q(\mathrm{Cl}(G)^*;R)\cong\RH^{r-q-3}(\mathrm{Cl}(G);R)$.
\item For a nonempty finite simplicial complex $K$ there is a co-bipartite graph $\Gamma(K)$ with $|\mathrm{Cl}(\Gamma(K))|\simeq\Sigma|K|$ that can be computed in polynomial time.
\end{alphaenumerate}
\end{lemma}

\begin{theorem} \label{cor:homological-dimension-connectivity-hardness}
For simplicial complexes represented by their facets and clique complexes represented by graphs, $(\mathbf{HC})$ and $(\mathbf{HD})$ are NP-hard and $(\mathbf{HC}_{>})$ and $(\mathbf{HD}_{<})$ are coNP-hard.
\end{theorem}

\begin{proof}
Let $\varphi$ be a CNF formula on $n\geq 3$ variables and $G$ be the comparability graph of $P_\varphi$, which can be constructed in polynomial time by Lemma \ref{lem:reduction-poset-polynomial-construction} and \ref{lem:input-conversion}. By Theorem \ref{thm:main}, $\RH_{n-1}(\mathrm{Cl}(G);R)\cong R^{s(\varphi)}$ and $\RH_{i}(\mathrm{Cl}(G);R)=0$ for $0\leq i<n-1$; see \cite[pp.~253, 256]{tomDieck2008}. 
For complexes with free integral homology the universal coefficients theorem implies $\RH_k(K;R)\cong \RH^k(K;R)$ \cite[Prop.~11.9.1 and~11.9.4]{tomDieck2008} and their Alexander duals and suspensions also have free integral homology. Let $d\coloneqq \vert V(G)\vert-n-2$. Transformation (a) of Lemma \ref{lem:range-representations} yields $K=\mathrm{Cl}(G)^*$ such that $\RH_d\big(K;R\big)\cong R^{s(\varphi)}$ and $\RH_q\big(K;R\big)=0$ for $q>d$. Applying transformation (b) to $K$ yields a graph $\Gamma$ such that $\vert\mathrm{Cl}(\Gamma)\vert\simeq\Sigma \vert K\vert$. It follows that $\RH_{d+1}\big(\mathrm{Cl}(\Gamma);R\big)\cong R^{s(\varphi)}$ and that $\RH_q\big(\mathrm{Cl}(\Gamma);R\big)=0$ for $q>d+1$. For $c\coloneqq \vert V(\Gamma)\vert-d-4$, applying transformation (a) to $\Gamma$ yields $L=\mathrm{Cl}(\Gamma)^*$ such that $\RH_c\big(L;R\big)\cong R^{s(\varphi)}$ and $\RH_q\big(L;R\big)=0$ for $q<c$. All of these transformations can be computed in polynomial time and we obtain
\begin{equation*}
\begin{tikzcd}
\varphi\in \text{SAT} \arrow[dr,Leftrightarrow,shorten=8pt] &[-40pt] &[-40pt] \mathrm{HD}(K;R)=d \arrow[dr,Leftrightarrow,shorten=8pt] &[-40pt] &[-40pt] \mathrm{HC}(L;R)=c \\
& \mathrm{HC}(\mathrm{Cl}(G);R)=n-1 \arrow[ur,Leftrightarrow,shorten=8pt] & & \mathrm{HD}(\mathrm{Cl}(\Gamma);R)=d+1 \arrow[ur,Leftrightarrow,shorten=8pt] \\
\varphi\notin \text{SAT} \arrow[dr,Leftrightarrow,shorten=8pt] &[-40pt] &[-40pt] \mathrm{HD}(K;R)<d \arrow[dr,Leftrightarrow,shorten=8pt] &[-40pt] &[-40pt] \mathrm{HC}(L;R)>c \\
& \mathrm{HC}(\mathrm{Cl}(G);R)>n-1 \arrow[ur,Leftrightarrow,shorten=8pt] & & \mathrm{HD}(\mathrm{Cl}(\Gamma);R)<d+1 \arrow[ur,Leftrightarrow,shorten=8pt] 
\end{tikzcd}.
\end{equation*}
Thus, we have reductions from SAT and its complement to the respective problems.
\end{proof}


\subsection{Path homology and directed flag homology of digraphs} \label{subsec:path-directed-flag}

We now use the hardness theorem for poset homology to derive hardness theorems for path and directed flag homology of digraphs. For a finite simple digraph $D=(V,E)$, let $A_k(D;R)\coloneqq \mathrm{span}_R\{v_0\cdots v_k\mid v_i\in V \text{ and } (v_{i-1},v_i)\in E\}$ be the $R$-module of \emph{allowed paths} in $D$. Define $\partial(v_0\cdots v_k)=\sum_{i=0}^{k}(-1)^iv_0\cdots\widehat{v_i}\cdots v_k$, where terms containing consecutive equal vertices are zero. Now let $\Omega_k(D;R)=\bigl\{c\in A_k(D;R)\bigm|\partial c\in A_{k-1}(D;R)\bigr\}$. The \emph{regular path homology} of $D$ is defined as $H_k(D;R)\coloneqq H_k\big(\Omega(D;R),\partial\big)$; see \cite{GrigoryanLinMuranovYau2020,MuranovJimenez2023}.

The \emph{directed flag complex} $\mathrm{dFl}(D)$ is the ordered simplicial complex whose $k$-simplices are the tuples $(v_0,\ldots,v_k)$ of distinct vertices such that $(v_i,v_j)\in E$ for every $i<j$. Its simplicial homology $H_k\big(\mathrm{dFl}(D);R\big)$ is called the \emph{directed flag homology} of $D$; see \cite{LuetgehetmannGovcSmithLevi2019}. 

\begin{theorem} \label{cor:path-homology-hardness}
For a digraph $D$ and $\ell\in\N_0$, deciding if $H_\ell(D;R)\neq 0$ or $H_\ell\bigl(\mathrm{dFl}(D);R\bigr)\neq 0$ is NP-hard and computing $\rank_R H_\ell(D;R)$ or $\rank_R H_\ell\bigl(\mathrm{dFl}(D);R\bigr)$ is \#P-hard.
\end{theorem}

\begin{proof}
Let $\ell\geq 1$ and $\mathcal{H}(P)$ be the Hasse diagram of a finite poset $P$. Compute its transitive closure $T$ in polynomial time \cite{Warshall1962}. The allowed paths and directed flag simplices of the digraph $T$ are exactly the strict chains of $P$. Since chains are closed under vertex deletions $\Omega_\bullet(T;R)=A_\bullet(T;R)$ and both chain complexes have the same generators and boundaries as $C_\bullet(\Delta(P);R)$. Therefore, $H_k(T;R)\cong H_k\bigl(\mathrm{dFl}(T);R\bigr)\cong H_k(\Delta(P);R) \cong H_k(P;R)$, for every $k\geq0$, which implies that we can reduce $(\mathbf{HN})$ and $(\mathbf{HR})$ for poset inputs to path and directed flag homology. The claimed hardness then follows from Theorem \ref{thm:hardness-finite-spaces}.
\end{proof}


\subsection{Homological invariants for algebraic structures on posets} \label{subsec:algebraic-invariants}

Finally, we derive hardness results for computing homological invariants for algebraic structures on posets. Let $\F$ be a field. We regard a finite poset $P$ as a category with a unique morphism $x\rightarrow y$ whenever $x\leq y$. A functor $F\colon P\rightarrow\Vect$ assigns a (finite-dimensional) $\F$-vector space $F(x)$ to each $x\in P$ and a linear map $F(x\leq y)$ to all $x\leq y\in P$ such that compositions along different paths in $P$ commute. We encode $F$ on $\mathcal{H}(P)$ by labeling each vertex $x\in P$ by $\dim F(x)$ and each edge $x<y$ by a matrix representation of $F(x<y)$.

Functors $F,G\colon P\rightarrow\Vect$ and $M\colon P^{\mathrm{op}}\rightarrow\Vect$ have many interpretations: With the downset topology, $F$ and $M$ can be viewed as a cosheaf and a sheaf on the finite $T_0$ space $P$; see \cite{Ladkani2008,Curry2014} for the case of the upset topology exchanging $P$ and $P^\mathrm{op}$. They can also be viewed as right and left modules over the incidence algebra $I_P$ of the poset \cite{Ladkani2008}, or as $P$-persistence modules \cite{BauerBruestleScoccola2026}. We consider their invariants $\Ext_P^k(F,G)$ and $\Tor^P_k(M,F)$, which are defined as the derived $\Hom_P$ and $\otimes_P$ \cite{Webb2007,Weibel_1994}. Additionally, we consider their following special cases: cosheaf homology $H_k(P;F)$, sheaf cohomology $H^k(P,M)$ \cite{Curry2014}, Hochschild cohomology $HH^k(I_P)$ \cite{Witherspoon2019}, and M\"obius homology $H_k^\downarrow F(a)$ \cite{PatelSkraba2026}. For $a\in P$, $\dim H_k^\downarrow F(a)$ is the entry at $a$ of the Betti table $\beta_{k,\bullet}(F)$ \cite{BauerBruestleScoccola2026}, which records the multiplicity of the indecomposable projective generated at $a$ in the $k$-th term of a minimal projective resolution of $F$ \cite{MorozovScoccola2025}.

\begin{definition} \label{def:algebraic-problems}
We consider the following problems in their decision and counting version:
\begin{enumerate}
\item $\Ext$: Given $(\mathcal{H}(P),F,G,\ell)$, decide if $\Ext_P^\ell(F,G)\neq 0$ or compute $\dim \Ext_P^\ell(F,G)$.
\item $\Tor$: Given $(\mathcal{H}(P),M,F,\ell)$, decide if $\Tor^P_\ell(M,F)\neq 0$ or compute $\dim \Tor^P_\ell(M,F)$.
\item Cosheaf homology: Given $(\mathcal{H}(P),F,\ell)$, decide if $H_\ell(P;F)\neq 0$ or compute $\dim H_\ell(P;F)$.
\item Sheaf cohomology: Given $(\mathcal{H}(P),M,\ell)$, decide if $H^\ell(P;M)\neq 0$ or compute $\dim H^\ell(P;M)$.
\item Hochschild cohomology: Given $(\mathcal{H}(P),\ell)$, decide if $HH^\ell(I_P)\neq 0$ or compute $\dim HH^\ell(I_P)$.
\item M\"obius homology: Given $(\mathcal{H}(P),F,a,\ell)$, decide if $H_\ell^\downarrow F(a)\neq 0$ or compute $\dim H_\ell^\downarrow F(a)$.
\item Betti tables: Given $(\mathcal{H}(P),F,a,\ell)$, decide if $\beta_{\ell,a}(F)\neq 0$ or compute $\beta_{\ell,a}(F)$. 
\end{enumerate}
\end{definition}

\begin{theorem}\label{thm:algebraic-invariants}
For each problem in Definition~\ref{def:algebraic-problems}, the decision version is NP-hard and the counting version is \#P-hard.
\end{theorem}

\begin{proof}
Given $\ell\geq 1$ and a poset $P$ represented as $\mathcal{H}(P)$, construct the poset $Q\coloneqq P\cup\{t\}$ such that $x<t$ for all $x\in P$. Define $\F_P\colon P\rightarrow \Vect$ by $\F_P(x)\coloneqq\F$ and $\F_P(x\leq y)\coloneqq\id$ for all $x\leq y\in P$ and $S_t\colon Q\rightarrow\Vect$ by $S_t(t)\coloneqq \F$ and $S_t(x)\coloneqq 0$ for all $x\in P$. We obtain:
\begin{alphaenumerate}
    \item $\Tor_\ell^P(\F_{P^{\mathrm{op}}},\F_P)\cong H_\ell(P;\F_P)\cong H_\ell(\Delta(P);\F)$ \hspace{5pt} \cite[Thm.~5.3]{Webb2007} \cite[Thm.~5.6]{Prasolov2025}.
    \item $\Ext_{P^{\mathrm{op}}}^\ell(\F_{P^{\mathrm{op}}},\F_{P^{\mathrm{op}}})\cong H^\ell(P;\F_{P^{\mathrm{op}}})\cong H^\ell(\Delta(P^{\mathrm{op}});\F)$ \hspace{5pt} \cite[Thm.~5.3]{Webb2007} \cite[Cor.~3.20]{Ladkani2008}.
    \item $\Ext_P^\ell(\F_P,\F_P)\cong HH^\ell(I_P)\cong H^\ell(\Delta(P);\F)$  \hspace{5pt} \cite[Thm.~3.19, Cor.~3.20]{Ladkani2008}.
    \item $H_{\ell+1}^\downarrow\F_Q(t) \cong \Ext_Q^{\ell+1}(\F_Q,S_t)\cong H^\ell(\Delta(P);\F)$ \hspace{1pt} \cite[Prop.~A.11]{BauerBruestleScoccola2026} \cite[Prop.~2.1]{Baclawski1980}.
\end{alphaenumerate}
Moreover, $\beta_{\ell+1,t}(\F_Q)=\dim H_{\ell+1}^\downarrow\F_Q(t)$ \cite[Thm.~A.1]{BauerBruestleScoccola2026},  $\vert\Delta(P^{\mathrm{op}})\vert=\vert\Delta(P)\vert\simeq P$ \cite[Thm.~1.4.6]{Barmak2011}, and $H_\ell(P;\F)\cong H^\ell(P;\F)$ over a field. Since $\mathcal{H}(Q)$, $\F_P$, $\F_{P^{\mathrm{op}}}$, $\F_Q$, and $S_t$ can clearly be computed in polynomial time, we have a reduction of $(\mathbf{HN})$ and $(\mathbf{HR})$ for poset inputs to the respective problems in Definition~\ref{def:algebraic-problems}. Theorem \ref{thm:hardness-finite-spaces} then implies the claimed hardness.
\end{proof}


\section{Conclusion} \label{sec:conclusion}

We established a polynomial-time construction that encodes the satisfying assignments of a CNF formula $\varphi$ in the weak homotopy type of a poset $P_\varphi$. It provides a topological perspective on SAT and shows that computing the homology of finite posets is at least as hard as solving SAT. This raises the following theoretical and practical questions for future work: Assuming $\mathrm{P}\neq\mathrm{NP}$, where is the boundary between classes of posets that admit polynomial-time homology algorithms, such as CW posets~\cite{Bjorner1984,DlotkoKaczynskiMrozekWanner2011}, and those for which no such algorithm exists? Are techniques developed in computational topology to simplify representations of spaces and speed up homology computations useful for SAT solving? Do established SAT solving techniques admit topological interpretations? Given the broad connections between poset topology and other areas of mathematics~\cite{Wachs2007}, another direction for future work is to explore further consequences of our results for computational complexity.


\section*{Acknowledgements}

I thank my PhD advisor, Michael Kerber, for the many hours he spent discussing this problem with me during my doctoral studies. I also thank Lasse Wulf for pointing out to me that the hardness proof in~\cite{AdamaszekStacho2016} does not extend to co-interval graphs (the co-chordal comparability graphs), since their clique complexes admit a polynomial-time test for nonzero reduced homology in a given degree. At the time, I was unaware that Adamaszek and Stacho had already given such an algorithm~\cite{AdamaszekStacho2012}. Finally, I thank the Austrian Science Fund (FWF) for supporting the early stages of this work through grants P 33765-N and W1230, and the Max Planck Society for supporting its completion through the Max Planck Institute of Molecular Cell Biology and Genetics in Dresden.


\bibliography{lib}

@inproceedings{AdamaszekStacho2012,
  author    = {Adamaszek, Micha{\l} and Stacho, Juraj},
  title     = {Algorithmic complexity of finding cross-cycles in flag complexes},
  booktitle = {Proceedings of the Twenty-Eighth Annual Symposium on Computational Geometry},
  pages     = {51--60},
  publisher = {Association for Computing Machinery},
  year      = {2012},
  doi       = {10.1145/2261250.2261258}
}

@article{AdamaszekStacho2016,
  author    = {Adamaszek, Micha{\l} and Stacho, Juraj},
  title     = {Complexity of simplicial homology and independence complexes of chordal graphs},
  journal   = {Computational Geometry},
  volume    = {57},
  pages     = {8--18},
  publisher = {Elsevier},
  year      = {2016},
  doi       = {10.1016/j.comgeo.2016.05.003}
}

@article{AhoGareyUllman1972,
  author    = {Aho, Alfred V. and Garey, Michael R. and Ullman, Jeffrey D.},
  title     = {The transitive reduction of a directed graph},
  journal   = {SIAM Journal on Computing},
  volume    = {1},
  number    = {2},
  pages     = {131--137},
  publisher = {Society for Industrial and Applied Mathematics},
  year      = {1972},
  doi       = {10.1137/0201008}
}

@incollection{Anick1989,
  author    = {Anick, David J.},
  title     = {The computation of rational homotopy groups is {{\#P}}-hard},
  booktitle = {Computers in Geometry and Topology},
  series    = {Lecture Notes in Pure and Applied Mathematics},
  volume    = {114},
  pages     = {1--56},
  publisher = {Marcel Dekker},
  year      = {1989}
}

@book{arora2009computational,
  author    = {Arora, Sanjeev and Barak, Boaz},
  title     = {Computational Complexity: A Modern Approach},
  publisher = {Cambridge University Press},
  year      = {2009},
  doi       = {10.1017/CBO9780511804090}
}

@article{Baclawski1980,
  author    = {Baclawski, Kenneth},
  title     = {{Cohen--Macaulay} ordered sets},
  journal   = {Journal of Algebra},
  volume    = {63},
  number    = {1},
  pages     = {226--258},
  publisher = {Academic Press},
  year      = {1980},
  doi       = {10.1016/0021-8693(80)90033-2}
}

@book{Barmak2011,
  author    = {Barmak, Jonathan A.},
  title     = {Algebraic Topology of Finite Topological Spaces and Applications},
  series    = {Lecture Notes in Mathematics},
  volume    = {2032},
  publisher = {Springer},
  year      = {2011},
  doi       = {10.1007/978-3-642-22003-6}
}

@misc{BauerBruestleScoccola2026,
  author        = {Bauer, Ulrich and Br{\"u}stle, Thomas and Scoccola, Luis},
  title         = {An algebraic introduction to persistence},
  publisher     = {arXiv},
  year          = {2026},
  archivePrefix = {arXiv},
  eprint        = {2604.07022}
}

@article{Bjorner1984,
  author    = {Bj{\"o}rner, Anders},
  title     = {Posets, regular {CW} complexes and {Bruhat} order},
  journal   = {European Journal of Combinatorics},
  volume    = {5},
  number    = {1},
  pages     = {7--16},
  publisher = {Academic Press},
  year      = {1984},
  doi       = {10.1016/S0195-6698(84)80012-8}
}

@article{Brown1957,
  author    = {Brown, Jr., Edgar H.},
  title     = {Finite computability of {Postnikov} complexes},
  journal   = {Annals of Mathematics},
  volume    = {65},
  number    = {1},
  pages     = {1--20},
  publisher = {Department of Mathematics, Princeton University},
  year      = {1957},
  doi       = {10.2307/1969664}
}

@article{BumbyCooperLatch1975,
  author    = {Bumby, Richard T. and Cooper, Ellis D. and Latch, Dana M.},
  title     = {Interactive computation of homology of finite partially ordered sets},
  journal   = {SIAM Journal on Computing},
  volume    = {4},
  number    = {3},
  pages     = {321--325},
  publisher = {Society for Industrial and Applied Mathematics},
  year      = {1975},
  doi       = {10.1137/0204026}
}

@article{CadekEtAl2014,
  author    = {{\v C}adek, Martin and Kr{\v c}{\'a}l, Marek and Matou{\v s}ek, Ji{\v r}{\'i} and Vok{\v r}{\'i}nek, Luk{\'a}{\v s} and Wagner, Uli},
  title     = {Extendability of continuous maps is undecidable},
  journal   = {Discrete \& Computational Geometry},
  volume    = {51},
  number    = {1},
  pages     = {24--66},
  publisher = {Springer},
  year      = {2014},
  doi       = {10.1007/s00454-013-9551-8}
}

@article{CarneroBravoAntolinCamarena2024,
  author    = {{Carnero Bravo}, Andr{\'e}s and {Antol{\'i}n Camarena}, Omar},
  title     = {Homotopy type through homology groups},
  journal   = {Bolet{\'i}n de la Sociedad Matem{\'a}tica Mexicana},
  volume    = {30},
  number    = {2},
  note      = {Article 28},
  publisher = {Springer},
  year      = {2024},
  doi       = {10.1007/s40590-024-00605-8}
}

@article{CianciOttina2017,
  author    = {Cianci, Nicol{\'a}s and Ottina, Miguel},
  title     = {A new spectral sequence for homology of posets},
  journal   = {Topology and its Applications},
  volume    = {217},
  pages     = {1--19},
  publisher = {Elsevier},
  year      = {2017},
  doi       = {10.1016/j.topol.2016.12.001}
}

@incollection{CollinsMiller1999,
  author    = {Collins, Donald J. and Miller, III, Charles F.},
  title     = {The word problem in groups of cohomological dimension 2},
  booktitle = {Groups {St Andrews} 1997 in {Bath}, {I}},
  series    = {London Mathematical Society Lecture Note Series},
  volume    = {260},
  pages     = {211--218},
  publisher = {Cambridge University Press},
  year      = {1999},
  doi       = {10.1017/CBO9781107360228.013}
}

@inproceedings{Cook1971,
  author    = {Cook, Stephen A.},
  title     = {The complexity of theorem-proving procedures},
  booktitle = {Proceedings of the Third Annual {ACM} Symposium on Theory of Computing},
  pages     = {151--158},
  publisher = {Association for Computing Machinery},
  year      = {1971},
  doi       = {10.1145/800157.805047}
}

@article{CuevasRozoEtAl2023,
  author    = {Cuevas-Rozo, Juli{\'a}n L. and Lamb{\'a}n, Laureano and Romero, Ana and Sarria, Humberto},
  title     = {Effective homological computations on finite topological spaces},
  journal   = {Applicable Algebra in Engineering, Communication and Computing},
  volume    = {34},
  number    = {1},
  pages     = {33--56},
  publisher = {Springer},
  year      = {2023},
  doi       = {10.1007/s00200-020-00462-8}
}

@phdthesis{Curry2014,
  author = {Curry, Justin M.},
  title  = {Sheaves, Cosheaves and Applications},
  school = {University of Pennsylvania},
  year   = {2014},
  doi = {10.48550/arXiv.1303.3255}
}

@article{DlotkoKaczynskiMrozekWanner2011,
  author    = {D{\l}otko, Pawe{\l} and Kaczynski, Tomasz and Mrozek, Marian and Wanner, Thomas},
  title     = {Coreduction homology algorithm for regular {CW}-complexes},
  journal   = {Discrete \& Computational Geometry},
  volume    = {46},
  number    = {2},
  pages     = {361--388},
  publisher = {Springer},
  year      = {2011},
  doi       = {10.1007/s00454-010-9303-y}
}

@article{FernandezMinian2016,
  author    = {Fern{\'a}ndez, Ximena and Minian, El{\'i}as G.},
  title     = {Homotopy colimits of diagrams over posets and variations on a theorem of {Thomason}},
  journal   = {Homology, Homotopy and Applications},
  volume    = {18},
  number    = {2},
  pages     = {233--245},
  publisher = {International Press},
  year      = {2016},
  doi       = {10.4310/HHA.2016.v18.n2.a13}
}

@article{GerstenhaberSchack1983,
  author    = {Gerstenhaber, Murray and Schack, Samuel D.},
  title     = {Simplicial cohomology is {Hochschild} cohomology},
  journal   = {Journal of Pure and Applied Algebra},
  volume    = {30},
  number    = {2},
  pages     = {143--156},
  publisher = {North-Holland},
  year      = {1983},
  doi       = {10.1016/0022-4049(83)90051-8}
}

@article{GilmoreHoffman1964,
  author    = {Gilmore, Paul C. and Hoffman, Alan J.},
  title     = {A characterization of comparability graphs and of interval graphs},
  journal   = {Canadian Journal of Mathematics},
  volume    = {16},
  pages     = {539--548},
  publisher = {University of Toronto Press},
  year      = {1964},
  doi       = {10.4153/CJM-1964-055-5}
}

@article{GrigoryanLinMuranovYau2020,
  author    = {Grigor'yan, Alexander A. and Lin, Yong and Muranov, Yuri V. and Yau, Shing-Tung},
  title     = {Path complexes and their homologies},
  journal   = {Journal of Mathematical Sciences},
  volume    = {248},
  number    = {5},
  pages     = {564--599},
  publisher = {Springer},
  year      = {2020},
  doi       = {10.1007/s10958-020-04897-9}
}

@book{Harary1969,
  author    = {Harary, Frank},
  title     = {Graph Theory},
  series    = {Addison-Wesley Series in Mathematics},
  publisher = {Addison-Wesley},
  year      = {1969}
}

@incollection{KaibelPfetsch2003,
  author    = {Kaibel, Volker and Pfetsch, Marc E.},
  title     = {Some algorithmic problems in polytope theory},
  booktitle = {Algebra, Geometry and Software Systems},
  pages     = {23--47},
  publisher = {Springer},
  year      = {2003},
  doi       = {10.1007/978-3-662-05148-1_2}
}

@article{KannanBachem1979,
  author    = {Kannan, Ravindran and Bachem, Achim},
  title     = {Polynomial algorithms for computing the {Smith} and {Hermite} normal forms of an integer matrix},
  journal   = {SIAM Journal on Computing},
  volume    = {8},
  number    = {4},
  pages     = {499--507},
  publisher = {Society for Industrial and Applied Mathematics},
  year      = {1979},
  doi       = {10.1137/0208040}
}

@article{Ladkani2008,
  author    = {Ladkani, Sefi},
  title     = {On derived equivalences of categories of sheaves over finite posets},
  journal   = {Journal of Pure and Applied Algebra},
  volume    = {212},
  number    = {2},
  pages     = {435--451},
  publisher = {Elsevier},
  year      = {2008},
  doi       = {10.1016/j.jpaa.2007.06.005}
}

@article{LuetgehetmannGovcSmithLevi2019,
  author    = {L{\"u}tgehetmann, Daniel and Govc, Dejan and Smith, Jason P. and Levi, Ran},
  title     = {Computing persistent homology of directed flag complexes},
  journal   = {Algorithms},
  volume    = {13},
  number    = {1},
  note      = {Article 19},
  publisher = {MDPI},
  year      = {2020},
  doi       = {10.3390/a13010019}
}

@article{McConnellSpinrad1999,
  author    = {McConnell, Ross M. and Spinrad, Jeremy P.},
  title     = {Modular decomposition and transitive orientation},
  journal   = {Discrete Mathematics},
  volume    = {201},
  number    = {1--3},
  pages     = {189--241},
  publisher = {Elsevier},
  year      = {1999},
  doi       = {10.1016/S0012-365X(98)00319-7}
}

@article{McCord1966,
  author    = {McCord, Michael C.},
  title     = {Singular homology groups and homotopy groups of finite topological spaces},
  journal   = {Duke Mathematical Journal},
  volume    = {33},
  number    = {3},
  pages     = {465--474},
  publisher = {Duke University Press},
  year      = {1966},
  doi       = {10.1215/S0012-7094-66-03352-7}
}

@article{Milnor1956,
  author    = {Milnor, John},
  title     = {Construction of universal bundles, {II}},
  journal   = {Annals of Mathematics},
  volume    = {63},
  number    = {3},
  pages     = {430--436},
  publisher = {Department of Mathematics, Princeton University},
  year      = {1956},
  doi       = {10.2307/1970012}
}

@article{Minian2012,
  author    = {Minian, El{\'i}as G.},
  title     = {Some remarks on {Morse} theory for posets, homological {Morse} theory and finite manifolds},
  journal   = {Topology and its Applications},
  volume    = {159},
  number    = {12},
  pages     = {2860--2869},
  publisher = {Elsevier},
  year      = {2012},
  doi       = {10.1016/j.topol.2012.05.027}
}

@inproceedings{MorozovScoccola2025,
  author    = {Morozov, Dmitriy and Scoccola, Luis},
  title     = {Computing {Betti} tables and minimal presentations of zero-dimensional persistent homology},
  booktitle = {41st International Symposium on Computational Geometry (SoCG 2025)},
  series    = {Leibniz International Proceedings in Informatics},
  volume    = {332},
  pages     = {69:1--69:15},
  publisher = {Schloss Dagstuhl -- Leibniz-Zentrum f{\"u}r Informatik},
  year      = {2025},
  doi       = {10.4230/LIPIcs.SoCG.2025.69}
}

@article{MuranovJimenez2023,
  author    = {Muranov, Yuri V. and Jim{\'e}nez, Rolando},
  title     = {Homology of transitive digraphs and discrete spaces},
  journal   = {Sbornik: Mathematics},
  volume    = {214},
  number    = {8},
  pages     = {1121--1139},
  publisher = {Steklov Mathematical Institute of the Russian Academy of Sciences},
  year      = {2023},
  doi       = {10.4213/sm9842e}
}

@article{PatelSkraba2026,
  author    = {Patel, Amit and Skraba, Primoz},
  title     = {{M{\"o}bius} homology},
  journal   = {Transactions of the American Mathematical Society},
  volume    = {379},
  number    = {4},
  pages     = {2653--2681},
  publisher = {American Mathematical Society},
  year      = {2026},
  doi       = {10.1090/tran/9549}
}

@misc{Prasolov2025,
  author        = {Prasolov, Andrei V.},
  title         = {Cosheaf homology},
  publisher     = {arXiv},
  year          = {2025},
  archivePrefix = {arXiv},
  eprint        = {2504.16149}
}

@mastersthesis{Renders2019,
  author = {Renders, Jens},
  title  = {Finite Topological Spaces in Algebraic Topology},
  school = {Ghent University},
  year   = {2019},
  url    = {https://lib.ugent.be/catalog/rug01:002782937}
}

@article{Rota1964,
  author    = {Rota, Gian-Carlo},
  title     = {On the foundations of combinatorial theory {I}. {T}heory of {M{\"o}bius} functions},
  journal   = {Zeitschrift f{\"u}r Wahrscheinlichkeitstheorie und Verwandte Gebiete},
  volume    = {2},
  number    = {4},
  pages     = {340--368},
  publisher = {Springer},
  year      = {1964},
  doi       = {10.1007/BF00531932}
}

@article{RouneSaenz2013,
  author    = {Roune, Bjarke H. and {S{\'a}enz-de-Cabez{\'o}n}, Eduardo},
  title     = {Complexity and algorithms for {Euler} characteristic of simplicial complexes},
  journal   = {Journal of Symbolic Computation},
  volume    = {50},
  pages     = {170--196},
  publisher = {Elsevier},
  year      = {2013},
  doi       = {10.1016/j.jsc.2012.07.003}
}

@article{SchmidhuberLloyd2023,
  author    = {Schmidhuber, Alexander and Lloyd, Seth},
  title     = {Complexity-theoretic limitations on quantum algorithms for topological data analysis},
  journal   = {PRX Quantum},
  volume    = {4},
  number    = {4},
  note      = {Article 040349},
  publisher = {American Physical Society},
  year      = {2023},
  doi       = {10.1103/PRXQuantum.4.040349}
}

@book{Stanley2012,
  author    = {Stanley, Richard P.},
  title     = {Enumerative Combinatorics, Volume 1},
  edition   = {Second},
  series    = {Cambridge Studies in Advanced Mathematics},
  volume    = {49},
  publisher = {Cambridge University Press},
  year      = {2012},
  doi       = {10.1017/CBO9781139058520}
}

@article{Tarjan1972,
  author    = {Tarjan, Robert E.},
  title     = {Depth-first search and linear graph algorithms},
  journal   = {SIAM Journal on Computing},
  volume    = {1},
  number    = {2},
  pages     = {146--160},
  publisher = {Society for Industrial and Applied Mathematics},
  year      = {1972},
  doi       = {10.1137/0201010}
}

@book{tomDieck2008,
  author    = {tom Dieck, Tammo},
  title     = {Algebraic Topology},
  series    = {EMS Textbooks in Mathematics},
  publisher = {European Mathematical Society},
  year      = {2008},
  doi       = {10.4171/048}
}

@article{Valiant1979,
  author    = {Valiant, Leslie G.},
  title     = {The complexity of enumeration and reliability problems},
  journal   = {SIAM Journal on Computing},
  volume    = {8},
  number    = {3},
  pages     = {410--421},
  publisher = {Society for Industrial and Applied Mathematics},
  year      = {1979},
  doi       = {10.1137/0208032}
}

@incollection{Wachs2007,
  author    = {Wachs, Michelle L.},
  title     = {Poset topology: Tools and applications},
  booktitle = {Geometric Combinatorics},
  series    = {IAS/Park City Mathematics Series},
  volume    = {13},
  pages     = {497--615},
  publisher = {American Mathematical Society},
  year      = {2007},
  doi       = {10.1090/pcms/013/09}
}

@article{Warshall1962,
  author    = {Warshall, Stephen},
  title     = {A theorem on {Boolean} matrices},
  journal   = {Journal of the ACM},
  volume    = {9},
  number    = {1},
  pages     = {11--12},
  publisher = {Association for Computing Machinery},
  year      = {1962},
  doi       = {10.1145/321105.321107}
}

@incollection{Webb2007,
  author    = {Webb, Peter J.},
  title     = {An introduction to the representations and cohomology of categories},
  booktitle = {Group Representation Theory},
  series    = {Fundamental Sciences},
  pages     = {149--173},
  publisher = {EPFL Press},
  year      = {2007},
  url       = {https://www-users.cse.umn.edu/~webb/Publications/CategoryAlgebras.pdf}
}

@book{Weibel_1994,
  author    = {Weibel, Charles A.},
  title     = {An Introduction to Homological Algebra},
  series    = {Cambridge Studies in Advanced Mathematics},
  volume    = {38},
  publisher = {Cambridge University Press},
  year      = {1994},
  doi       = {10.1017/CBO9781139644136}
}

@book{Witherspoon2019,
  author    = {Witherspoon, Sarah J.},
  title     = {Hochschild Cohomology for Algebras},
  series    = {Graduate Studies in Mathematics},
  volume    = {204},
  publisher = {American Mathematical Society},
  year      = {2019},
  doi       = {10.1090/gsm/204}
}


\section*{AI Statement}

I started working on a project on the complexity of poset homology around 2022. I conjectured that computing poset homology is hard and explored several approaches to proving it. One of the approaches I developed at the time was a direct reduction from SAT starting with the assignment poset of Definition \ref{def:assignment-poset}. I had shown that this poset has the weak homotopy type of a wedge sum of spheres, one for each truth assignment. My idea for a reduction was to fill all spheres that correspond to nonsatisfying assignments by adding points to the poset. I tried several ways to carry out this strategy but I could not complete the proof. While exploring other approaches, I also worked out the connections between poset homology and the other problems in Section~\ref{sec:consequences}. By that point, I knew how to derive the results of that section if I could complete the reduction. Eventually I set the project aside. 

As AI models became more capable (starting with GPT-o1), I began discussing the problem with them. I returned to it when a new model appeared, largely out of curiosity about what it could do with a problem I knew well. I described the conjecture, the approaches I had tried, and where I had got stuck. For a long time these conversations brought no progress. The breakthrough came during a discussion with GPT-5.5. It pointed me to the poset mapping cone (Definition \ref{def:poset-mapping-cone}) and suggested coning off subposets as in Definition \ref{def:clause-subposets}. 

These two suggestions gave me what I needed to carry my earlier strategy through to a complete proof. Based on the input from GPT-5.5, I worked out the details of the construction and the proof presented in Section \ref{sec:construction} myself and take full responsibility for their correctness. The structure and exposition of the article are entirely my own. In writing the article, I used AI only for polishing the language (correcting mistakes, improving formulations or shortening sentences), proofreading, and to create Figures 1-4 and 7.

\end{document}